\documentclass[11pt,letterpaper]{article}
\usepackage[T1]{fontenc}
\usepackage[utf8]{inputenc}
\usepackage{lmodern,amsmath,amssymb,amsthm,mathtools,microtype}
\usepackage[letterpaper,top=.96in,bottom=.94in,left=1.1in,right=1.1in,footskip=.38in]{geometry}
\usepackage{xcolor}
\definecolor{linkink}{HTML}{244F62}
\usepackage[unicode,colorlinks=true,allcolors=linkink,bookmarksnumbered=true]{hyperref}
\hypersetup{pdftitle={Hunt's hypothesis for subordinators between two powers and for independent sums},
 pdfauthor={Wei Sun},pdfsubject={Hunt's hypothesis for subordinators and independent sums},
 pdfkeywords={Getoor's conjecture, Hunt's hypothesis, subordinator, independent sums, Fourier energy}}
\newtheorem{theorem}{Theorem}[section]
\newtheorem{proposition}[theorem]{Proposition}
\newtheorem{corollary}[theorem]{Corollary}
\newtheorem{lemma}[theorem]{Lemma}
\theoremstyle{remark}
\newcommand{\R}{\mathbb R}\newcommand{\N}{\mathbb N}
\newcommand{\HH}{\mathrm{(H)}}\newcommand{\re}{\operatorname{Re}}\newcommand{\im}{\operatorname{Im}}
\newcommand{\ind}{\mathbf 1}\newcommand{\E}{\mathbb E}
\newcommand{\doi}[1]{\href{https://doi.org/#1}{doi:\nolinkurl{#1}}}
\newcommand{\arx}[1]{\href{https://arxiv.org/abs/#1}{arXiv:#1}}
\numberwithin{equation}{section}
\title{\vspace{-2.05\baselineskip}\LARGE Hunt's hypothesis for subordinators\\[2pt]
  between two powers and for independent sums}
\author{Wei Sun\\[3pt]
  \small Department of Mathematics and Statistics\\
  \small Concordia University\\
  \small Montreal, H3G 1M8, Canada\\
  \small\href{mailto:wei.sun@concordia.ca}{\texttt{wei.sun@concordia.ca}}}
\date{}
\newcommand{\typeintro}{\section{A counterexample for every pair of powers}\label{sec:newtype}}
\newcommand{\typesub}[1]{\subsection{#1}}
\newcommand{\logintro}{\section{Logarithmic deviations from a single power}\label{sec:log}}
\newcommand{\logsub}[1]{\subsection{#1}}
\newcommand{\halfintro}{\section{A smaller logarithmic gap at order one half}\label{sec:half}}
\newcommand{\halfsub}[1]{\subsection{#1}}
\begin{document}
\maketitle
\enlargethispage{\baselineskip}
\vspace{-1.05\baselineskip}
\begin{abstract}
Hu and Sun asked whether a driftless subordinator satisfies Hunt's hypothesis \(\HH\) when its L\'evy density lies between two prescribed powers near zero. For every \(0<\alpha<\beta<1\), we construct a counterexample with a smooth density that attains both orders, \(x^{-1-\alpha}\) and \(x^{-1-\beta}\), along sequences tending to zero. The real part of its characteristic exponent grows at least as \(|\xi|^\alpha\). To prove that \(\HH\) fails, we exhibit a singular continuous probability measure of finite \(1\)-energy whose limiting energy is positive. We also consider bounds with a common power \(\alpha\) and logarithmic exponents differing by \(P\). Every process in this class satisfies \(\HH\) for \(P\le 2-\alpha\). Counterexamples exist above an explicit threshold for each \(\alpha\), and for every \(P>8\) when \(\alpha=1/2\). Finally, we construct independent subordinators that each satisfy \(\HH\) although their sum and their joint process fail it. This answers two further questions of Hu and Sun. In a finite family, every nonempty proper subsum and subvector can satisfy \(\HH\). We also give countable decompositions and two-sided examples with a prescribed jump-density ratio. One probability measure has finite energy for the full sum and infinite energy for every nonempty proper subsum.
\end{abstract}

\section{Introduction}\label{sec:intro}
A Markov process \(Y=(Y_t)_{t\ge0}\) satisfies Hunt's hypothesis \(\HH\) if every semipolar set for \(Y\) is polar. Write \(\mathbb P^x\) for the law of \(Y\) started at \(x\). For a set \(B\), let \(T_B=\inf\{t>0:Y_t\in B\}\). A set is thin if it is contained in a nearly Borel set \(B\) such that \(\mathbb P^x(T_B=0)=0\) for every \(x\). It is semipolar if it is contained in a countable union of thin sets. It is polar if it is contained in a nearly Borel set \(B\) such that \(\mathbb P^x(T_B<\infty)=0\) for every \(x\).

Bertoin \cite[pp.~101, 118]{Bertoin99} attributes to Getoor the conjecture that every driftless subordinator satisfies \(\HH\). Hu and Sun \cite[Proposition~1.6]{HS12} proved that zero drift is necessary. The counterexample in \cite[Theorem~1.1]{First} has Blumenthal--Getoor index zero. We begin with an atomic example in which the position of the process determines the time modulo two.

\subsection{An atomic example}\label{sec:atomic}
Let \(a_1=2\) and \(a_{n+1}=a_n^2\). Take independent Poisson processes \(N_n\) of rates \(a_n/2\), and put
\[
  S_t=\sum_{n\ge1}\frac{N_n(t)}{a_{n+1}},\qquad
  \Pi=\sum_{n\ge1}\frac{a_n}{2}\,\delta_{1/a_{n+1}}.
\]
For each \(T>0\), the series at \(T\) has finite expectation \((T/2)\sum_n a_n^{-1}\). Since the summands are increasing, the series converges almost surely uniformly on bounded time intervals. The Laplace transforms of the Poisson processes show that \(S\) is a driftless subordinator with Lévy measure \(\Pi\). Thus \(\Pi((0,\infty))=\infty\) and \(\int x\,\Pi(dx)=\frac12\sum_n a_n^{-1}<\infty\).

To see how the time can be recovered, fix a nonnegative rational \(r\). The variable \(N_n(r)/a_n\) has mean \(r/2\) and variance \(r/(2a_n)\). By Chebyshev's inequality and the Borel--Cantelli lemma, \(N_n(r)/a_n\to r/2\) almost surely, simultaneously for all such \(r\). Monotonicity in time gives \(N_n(t)/a_n\to t/2\) for every \(t\ge0\) on the same event. For \(k<n\), the integer \(a_{k+1}\) divides \(a_n\). Thus in \(a_n S_t\) each term with \(k<n\) is an integer, and the term with \(k=n\) is \(N_n(t)/a_n\). The remaining sum tends to zero. Indeed, \(M_t=\sup_k N_k(t)/a_k<\infty\), and \(a_{k+1}\ge 2a_k\) gives
\[
  0\le a_n\sum_{k>n}\frac{N_k(t)}{a_{k+1}}
       \le M_t a_n\sum_{k>n}\frac1{a_k}\le\frac{2M_t}{a_n}.
\]
Consequently, almost surely,
\[
               \lim_{n\to\infty}e^{2\pi i a_nS_t}=e^{\pi i t}
               \qquad\hbox{for every }t\ge0 .
\]

Now let \(D=\{y\in\R:e^{2\pi i a_n y}\to-1\}\). This is a Borel set. From zero, the positive times at which \(S\) visits \(D\) are exactly \(1,3,5,\ldots\). From any starting point \(x\), if \(x+S_s\) and \(x+S_t\) belong to \(D\) for \(s<t\), the quotient of their phases tends to \(e^{\pi i(t-s)}=1\). Hence \(t-s\) is a positive even integer. The visits cannot accumulate at zero, so \(D\) is thin from every starting point. Since \(\mathbb P^0(T_D=1)=1\), it is nonpolar. This proves that \(S\) fails \(\HH\).

The transition laws and resolvents of this example are singular. In fact, the whole path from zero lies in the Borel set \(G\) where \(e^{2\pi i a_n y}\) converges. On \(G\) the successive quotients \(e^{2\pi i(a_{n+1}-a_n)y}\) tend to one. Integrating over \(G\cap[-m,m]\), dominated convergence gives its Lebesgue measure, whereas the Riemann--Lebesgue lemma gives zero because \(a_{n+1}-a_n\to\infty\). Thus \(G\) is Lebesgue-null.

\subsection{Main results}
We now ask how closely the Lévy density of a counterexample can follow a prescribed power at the origin.

We use Fourier energy to test \(\HH\). For a L\'evy process \(Y\) on \(\R^d\), write \(\E^0 e^{i\langle\xi,Y_t\rangle}=e^{-t\psi_Y(\xi)}\). If \(\nu\) is a finite positive measure, let \(\widehat\nu(\xi)=\int e^{i\langle\xi,x\rangle}\nu(dx)\). For \(q>0\), put
\[
 E_q^Y(\nu)=\int_{\R^d}
 \frac{q+\re\psi_Y(\xi)}{(q+\re\psi_Y(\xi))^2+(\im\psi_Y(\xi))^2}
 |\widehat\nu(\xi)|^2\,d\xi .
\]
The processes in Theorems~\ref{th:pair}--\ref{th:opening} have Lebesgue resolvent densities, so their \(1\)-excessive functions are lower semicontinuous \cite[Theorem~2.1]{Hawkes}. In this setting Hu, Sun and Zhang \cite[Theorem~5.1]{HSZ} proved that \(\HH\) holds if and only if \(E_q^Y(\nu)\to0\) as \(q\to\infty\) for every finite positive measure \(\nu\) with \(E_1^Y(\nu)<\infty\).

Hu and Sun \cite[Definition~4.1 and Theorem~4.2]{HS16} proved that a pure-jump subordinator whose L\'evy density lies between two distinct powers is a sum of two independent subordinators of the same type, each satisfying \(\HH\). They asked whether the original subordinator must also satisfy \(\HH\) \cite[discussion preceding Example~4.10]{HS18}, \cite[discussion preceding Theorem~2.29]{Survey}. The following theorem gives a negative answer for every pair of distinct powers.
\begin{theorem}\label{th:pair}
For every \(0<\alpha<\beta<1\) there is a conservative driftless subordinator \(S\) that fails \(\HH\). Its L\'evy measure \(\Pi(dx)=j(x)\,dx\) has infinite total mass and finite first moment,
\[
             \Pi((0,\infty))=\infty,\qquad \int_0^\infty x\,\Pi(dx)<\infty .
\]
The density \(j\) is strictly positive and \(C^\infty\) on \((0,\infty)\). For some \(c,C>0\),
\[
             c x^{-1-\alpha}\le j(x)\le Cx^{-1-\beta}\qquad(0<x\le1),
\]
and each order is attained along a sequence decreasing to zero. At every \(t>0\), \(S_t\) has a smooth density with all derivatives bounded. Every positive-order resolvent has a Lebesgue density. There is a singular continuous probability measure \(\nu\) with \(E_1^S(\nu)<\infty\) and \(\lim_{q\to\infty}E_q^S(\nu)>0\).
\end{theorem}
The condition \(\Pi((0,\infty))=\infty\) is called \emph{infinite activity}. Almost surely \(S\) makes infinitely many jumps in every time interval of positive length. Their sizes have a finite sum on each bounded interval. Indeed, the number of jumps larger than \(\varepsilon>0\) during \((0,t]\) is Poisson with mean \(t\Pi((\varepsilon,\infty))\). This mean increases to infinity as \(\varepsilon\downarrow0\). The expected sum of all jump sizes is \(t\int_0^\infty x\,\Pi(dx)<\infty\) \cite[Chapter~I, \S1]{Bertoin96}.

When the two powers coincide, the sector estimate gives \(\HH\) \cite[Proposition~3.5]{HSZ}. For \(\alpha<\beta\), the proof in Section~\ref{sec:newtype} begins by adding narrow smooth bumps to the density \(e^{-x}x^{-1-\alpha}\). When the digit sum is small, cancellation between the last two digits makes the corresponding Fourier weight small. When the digit sum is large, we use its size to bound the error in the exponent. This allows \(\beta-\alpha\) to be arbitrarily small.

We next keep the power fixed and vary only a logarithmic factor. Write \(L(z)=\log(e+z)\).
\begin{theorem}\label{th:logs}
Let \(0<\alpha<1\), \(l\in\mathbb R\), and \(P\ge0\). Consider the conservative driftless subordinators whose L\'evy densities are bounded below by \(c x^{-1-\alpha}L(1/x)^l\) and above by \(Cx^{-1-\alpha}L(1/x)^{l+P}\) near zero for some \(c,C>0\).
Every such subordinator satisfies \(\HH\) if \(P\le2-\alpha\). For every \(P>P_0(\alpha)\) given by \eqref{lo:optimized}, this class contains a counterexample with the regularity and energy properties of Theorem~\ref{th:pair}. When \(\alpha=1/2\) the counterexample conclusion holds for every \(P>8\). For every \(P>2-\alpha\), the class also contains an example satisfying \(\HH\) for which Rao's increasing-function test fails.
\end{theorem}
At \(\alpha=1/2\), Section~\ref{sec:log} proves \(\HH\) for every subordinator in this class when \(P\le3/2\), and Section~\ref{sec:half} constructs counterexamples for every \(P>8\). For example, when \(P=9\), two smooth subordinators can attain the same lower and upper density orders. Both fail Rao's increasing-function test, and exactly one satisfies \(\HH\).

Hu and Sun asked whether the sum of two independent L\'evy processes satisfying \(\HH\) must satisfy \(\HH\), and whether their common-time joint process must do so \cite[Section~5, Question~7, and Section~3.2, Question~\(4'\)]{Survey}. Their Example~3.5 gives a pair with a shared Brownian component whose marginals satisfy \(\HH\) and whose joint process fails it. For independent processes, Remark~5.1(ii) of the same survey relates the two questions by projection onto the diagonal. Sufficient conditions for the sum to satisfy \(\HH\) were obtained in \cite[Theorem~4.1]{HS18}.

\begin{theorem}\label{th:opening}
For each integer \(m\ge2\), there are independent conservative driftless subordinators \(X_1,\ldots,X_m\) such that, for every nonempty proper \(I\subset\{1,\ldots,m\}\), both \(\sum_{i\in I}X_i\) and \((X_i)_{i\in I}\) satisfy \(\HH\). The full sum and full joint process fail \(\HH\). For any prescribed \(0<\alpha<\beta<1\), every nonempty scalar subsum can have the same two power bounds as in Theorem~\ref{th:pair}, attaining both orders. Alternatively the full sum can have the index-zero law of \cite[Theorem 1.1]{First}. Each \(X_i\) has infinite activity, finite first moment and a strictly positive \(C^\infty\) L\'evy density on \((0,\infty)\). At each positive time its density has bounded continuous derivatives of every order, and each positive-order resolvent has a Lebesgue density.
\end{theorem}
Taking \(m=2\) gives negative answers to two questions in Hu and Sun's survey \cite{Survey}. Question~7 concerns the sum \(X_1+X_2\) and Question~\(4'\) the joint process \((X_1,X_2)\). For \(m>2\), even the joint process of any \(m-1\) coordinates satisfies \(\HH\).

The remainder of the paper is organized as follows. Section~\ref{sec:p1} gives a perturbation criterion for \(\HH\). Section~\ref{sec:family} uses it to split the jumps and gives the index-zero construction for Theorem~\ref{th:opening}. Section~\ref{sec:newtype} proves Theorem~\ref{th:pair}, and Section~\ref{sub:splitpowers} gives the construction for Theorem~\ref{th:opening} with two prescribed powers. Sections~\ref{sec:log} and~\ref{sec:half} prove Theorem~\ref{th:logs}. Section~\ref{sec:log} also characterizes the nondecreasing subpolynomial upper factors that guarantee Rao's test over a stable lower density. Section~\ref{sec:energy} compares the energy of the full sum with that of its proper subsums. Section~\ref{sec:reflect} treats the two-sided examples.

\section{A perturbation criterion}\label{sec:p1}
Classical sector criteria for \(\HH\) are due to Kanda \cite[Theorem~2]{Kanda} and Forst \cite{Forst}. We use Rao's increasing-function criterion \cite[Theorem~2]{Rao} to allow an independent perturbation that need only be controlled along a sequence of radii. Let \(B\) be a conservative L\'evy process in \(\R^d\) with a Lebesgue increment density at every \(t>0\). Suppose that there is a constant \(C>0\) such that
\begin{equation}\label{e:sector}
           |\im\psi_B(\xi)|\le C(1+\re\psi_B(\xi))\qquad(\xi\in\R^d).
\end{equation}
Let \(J\) be independent of \(B\), pure jump of finite variation and with zero deterministic drift in the uncompensated convention, so that
\[
 \psi_J(\xi)=\int(1-e^{i\langle\xi,y\rangle})\,\eta(dy),\qquad
 \int(1\wedge|y|)\,\eta(dy)<\infty.
\]
In particular a finite moment of the large jumps is unnecessary. Put
\[
 a_B(R)=\inf_{|\xi|\ge R}(1+\re\psi_B(\xi)),\qquad
 D_\eta(R)=\int(1\wedge R|y|)\eta(dy).
\]
\begin{proposition}\label{p:perturb}
If \(\liminf_{R\to\infty} D_\eta(R)/\log a_B(R)<\infty\), then \(B+J\) satisfies \(\HH\).
\end{proposition}
\begin{proof}
The Riemann--Lebesgue lemma applied to the density of \(B_1\) implies \(a_B(R)\to\infty\). Put \(\psi=\psi_B+\psi_J\), \(A=1+\re\psi\), and
\[
 f(u)=\max_{\xi:\,A(\xi)\le u}\frac{|1+\psi(\xi)|}{A(\xi)},\qquad u\ge1 .
\]
Each sublevel set is nonempty and compact. Thus \(f\) is finite and nondecreasing, \(f\ge1\), and \(|1+\psi|\le A f(A)\). We verify the integral condition in Rao's test for this choice of \(f\). Put \(u_R=a_B(R)/2\) for \(R\) sufficiently large. The sublevel \(A\le u_R\) lies inside \(|\xi|<R\). There the sine bound gives \(|\im\psi_J|\le D_\eta(R)\), and \eqref{e:sector} yields
\[
 f(u_R)\le 1+C+D_\eta(R).
\]
Choose \(R_k\to\infty\) with \(D_\eta(R_k)\le K\log a_B(R_k)\) for some fixed \(K\). Then \(s_k=\log u_{R_k}\to\infty\), and \(f(e^{s_k})\le Ms_k\) for a fixed \(M>0\) and all large \(k\). Monotonicity gives
\[
 \int_{e^{s_k/2}}^{e^{s_k}}\frac{du}{u f(u)}\ \ge\ \frac{s_k}{2f(e^{s_k})}\ \ge\ \frac1{2M}.
\]
If the integral were finite on a tail, its integral over these intervals would tend to zero because their left endpoints tend to infinity. This proves divergence on every tail.

At \(t>0\) the law of \(B_t+J_t\) is a convolution of a density with a probability. Its translates have densities, and integrating against \(e^{-qt}dt\) gives Lebesgue resolvent densities from every start. Translation continuity in \(L^1\) makes \(P_t\) strong Feller. For nonnegative \(1\)-excessive \(h\), \(P_t h=\sup_m P_t(h\wedge m)\) is lower semicontinuous and \(h=\sup_n e^{-1/n}P_{1/n}h\). Thus Rao's standing lower semicontinuity hypothesis and the hypotheses of his increasing-function criterion hold \cite[Theorem 2]{Rao}.
\end{proof}

\section{Splitting the jumps}\label{sec:family}
Let \(B\) and \(J\) be as in Section~\ref{sec:p1}. We partition the jumps of \(J\) by size so that each proper subsum satisfies the liminf condition of Proposition~\ref{p:perturb} along its own sequence of radii. The set of labels \(L\) will be finite of size at least two or countably infinite. Let \(w_i>0\) and \(\sum_{i\in L}w_i=1\). Write \(B^{(i)}\) for independent copies of \(B\) run at speeds \(w_i\).
\begin{proposition}\label{p:familysplit}
Under the structural hypotheses of Section~\ref{sec:p1}, one can partition \(\eta\) by jump size into measures \(\eta_i\) with the following properties. For every nonempty proper \(I\subset L\), the process with exponent
\[
 \psi_I(\xi)=w_I\psi_B(\xi)+\int(1-e^{i\langle\xi,y\rangle})\,\eta_I(dy),
 \quad w_I=\sum_{i\in I}w_i,\quad \eta_I=\sum_{i\in I}\eta_i,
\]
satisfies \(\HH\). For every finite nonempty proper \(I\), the vector of independent processes with exponents \((\psi_{\{i\}})_{i\in I}\) also satisfies \(\HH\). For finite \(L\) the sum of the independent processes has the law of \(B+J\).
\end{proposition}
\begin{proof}
Choose labels \(j_n\) so that each recurs infinitely often. Give \(|y|>1\) to one label, and put \(\delta_0=R_0=1\). At step \(n\) let \(M_n\) be the total of the mass on \(|y|>\delta_{n-1}\) previously assigned to labels other than \(j_n\). It is finite since all of \(\eta\) has finite mass there. First choose \(R_n>R_{n-1}+1\) with
\[
                 \log a_B(R_n/n)\ge n(1+M_n).
\]
Next choose \(0<\delta_n<\delta_{n-1}/2\) so that \(R_n\int_{0<|y|\le\delta_n}|y|\eta(dy)\le1\). Give the whole shell \(\delta_n<|y|\le\delta_{n-1}\) to \(j_n\). The outer boundary belongs to this shell. The small-jump estimate includes its inner boundary, which belongs to the next shell. For every \(I\) omitting \(j_n\), any assignment of the remaining jumps therefore satisfies
\begin{equation}\label{e:protected}
      D_{\eta_I}(R_n)\le M_n+1\le n^{-1}\log a_B(R_n/n).
\end{equation}
This bound holds simultaneously for all these subsets.

Fix \(j\notin I\) and restrict to \(j_n=j\). The background at speed \(w_I\) has lower envelope \(1+w_I(a_B-1)\ge w_Ia_B\). In particular its logarithm at \(R_n\) is at least \(\log a_B(R_n/n)+\log w_I\). Its densities and sector bound persist. The ratio in Proposition~\ref{p:perturb} tends to zero on this subsequence. For a finite group of \(k\) coordinates, the background in \(\R^{dk}\) has exponent \(\sum_{i\in I}w_i\psi_B(\xi_i)\), product densities and the bound \eqref{e:sector}, since \(\sum_{i\in I}w_i\le1\). Some coordinate has norm at least \(|\xi|/\sqrt{k}\), so its lower envelope at \(R_n\) is at least
\[
       (\min_{i\in I} w_i)\,a_B(R_n/\sqrt{k}).
\]
Eventually \(n\ge\sqrt{k}\). Each jump restriction is embedded in its coordinate axis, leaving the \(D\)-functional equal to \(D_{\eta_I}\). Proposition~\ref{p:perturb} applies again. Independent backgrounds and independent uncompensated jump processes realize the finite sums. Adding their exponents gives the asserted law of all increments and hence the c\`adl\`ag path law.
\end{proof}

For two labels of weights \(1/2,1/2\), one assigns the shells alternately. Suppose the L\'evy density of a driftless subordinator satisfies \(c x^{-1-\alpha}\le j(x)\le C x^{-1-\beta}\) on \((0,\delta]\), where \(0<\alpha<\beta<1\). Hu and Sun take \(\delta=1\) in \cite[Definition~4.1]{HS16}. Choose \(c x^{-1-\alpha}\ind_{(0,\delta]}(x)\) as the background density. For large \(|\xi|\), integration over \([1/(2|\xi|),1/|\xi|]\) gives \(\re\psi_B(\xi)\ge c'|\xi|^\alpha\). Splitting the jump integral at \(1/|\xi|\) gives \(|\psi_B(\xi)|=O(|\xi|^\alpha)\). Thus the background has densities and satisfies \eqref{e:sector}. Each summand retains half the lower bound on all of \((0,\delta]\) and inherits the upper bound there. Both satisfy \(\HH\), and their sum has the original law. This gives another proof of Hu and Sun's decomposition \cite[Theorem~4.2]{HS16}.

\subsection{The smooth counterexample as a full sum}
The subordinator \(S\) of \cite[Theorem 1.1]{First} has zero drift and L\'evy measure \(\Pi(dx)=v(x)\,dx+\eta(dx)\) on \(x>0\), where
\begin{align}
 v(x)&=e^{-x}\log(1+1/x)/x,\label{e:bg}\\
 \eta(dx)&=\sum_{j\ge1}(A_j/\epsilon_j)\varphi((x-x_j)/\epsilon_j)\,dx .\label{e:bumps}
\end{align}
Here \(\varphi\) is a nonnegative \(C^\infty\) probability density compactly supported in \((0,1)\). The parameters from \cite[Section 3]{First} are
\begin{gather}
 q_j=2^{16j^3},\quad b_j=2^{8j(j-1)},\quad m_j=2^{16j},\quad L_j=2^{20j},\label{e:rates}\\
 d_j=b_j/q_j,\quad x_j=1/q_{j+1},\quad A_j=q_{j+1}(d_j-d_{j+1}),\quad
 0<\epsilon_j\le x_j/4 .\notag
\end{gather}
In particular \(\epsilon_j=\min\{x_j/4,\exp[-2^j(1+A_j)]\}\), as in \cite[(3.3)]{First}. The Fourier estimates in Section~\ref{sec:energy} use this choice of widths. Since \(d_j\downarrow0\) and \(A_jx_j=d_j-d_{j+1}\), the bumps have first moment at most \(5d_1/4\). The background has infinite mass and finite first moment.

We write \(f\lesssim g\) if \(f\le Cg\) for some \(C>0\) depending only on the fixed parameters, and \(f\asymp g\) if both \(f\lesssim g\) and \(g\lesssim f\). For large \(z=|\xi|\), we integrate \(2\wedge zx\) against \(v(x)\,dx\), splitting at \(1/z\) and \(1\). This gives \(|\psi_B(\xi)|\lesssim1+\log^2 z\). On \(1/z\le x\le1/\sqrt z\) one has \(e^{-x}\log(1+1/x)\gtrsim\log z\), so
\[
 \re\psi_B(\xi)\gtrsim\log z\int_1^{\sqrt z}(1-\cos u)\frac{du}{u}
                       \gtrsim\log^2 z .
\]
Integration by parts bounds the cosine integral uniformly. Thus \(\log a_B(R)=2\log\log R+O(1)\), and \eqref{e:sector} follows by continuity on compact sets.

\begin{proof}[Proof of Theorem~\ref{th:opening} for the index-zero construction]
Apply Proposition~\ref{p:familysplit} to the measure \eqref{e:bumps}. For every nonempty proper set of indices, it gives \(\HH\) for both the scalar subsum and the corresponding coordinate vector. After choosing \(R_n\), we may take \(\delta_n\) in a gap \((5x_{j+1}/4,x_j)\) arbitrarily close to zero. Each \(\eta_i\) is then a locally finite sum of entire smooth bumps. Adding \(w_iv\) makes its full L\'evy density strictly positive on \((0,\infty)\). The full L\'evy measure has finite first moment and satisfies \(\int_0^1 x^p\Pi(dx)<\infty\) for every \(p>0\) \cite[Section 6.2]{First}. By domination, every scalar subsum has these properties and hence has index zero. The background gives infinite activity. For every \(t>0\) and integer \(p\ge0\),
\(\int |\xi|^p e^{-tw_i\re\psi_B(\xi)}d\xi<\infty\).
Fourier inversion gives the stated bounds on every derivative of the transition density. Time integration gives the resolvent densities.

The full sum has the law of \(S\), so \cite[Theorem 1.1]{First} gives its failure of \(\HH\). The orthogonal projection of the full vector onto its diagonal is the sum followed by the homeomorphism \(s\mapsto(s/m,\ldots,s/m)\). From any initial vector, hitting an inverse image under this projection is hitting the target from the projected initial state. All diagonal starting states occur. The projection lemma \cite[Lemma 3.4]{HS18} now gives failure for the full vector.
\end{proof}

\begin{corollary}\label{c:inf}
There is a countably infinite independent family of driftless subordinators as above for which every nonempty proper scalar subseries and every finite nonempty coordinate subvector satisfies \(\HH\). The full scalar series has the law of \(S\) and fails \(\HH\).
\end{corollary}
\begin{proof}
Take, for example, \(w_i=2^{-i}\). Use labels in the successive strings \(1\), \(1,2\), \(1,2,3\), and so on. Starting the summands at zero, for every integer \(T\ge1\),
\[
 \E\sum_i\sup_{t\le T}X_i(t)=\sum_i\E X_i(T)
       =T\int x\,[v(x)\,dx+\eta(dx)]<\infty .
\]
On a single event of probability one every subseries converges uniformly on compact time intervals and its limit is c\`adl\`ag. For each fixed index set the increment exponents add, by absolute convergence of the jump integrals, and the disjoint time increments remain independent in the limit. The full series has the law of \(S\). For each nonempty \(I\subsetneq\N\), the subseries \(\sum_{i\in I}X_i\) has exponent \(\psi_I\) and therefore satisfies \(\HH\) by Proposition~\ref{p:familysplit}. If \(I\) is finite, the proposition also gives \(\HH\) for the vector \((X_i)_{i\in I}\).
\end{proof}

\typeintro
\noindent\textit{Proof of Theorem~\ref{th:pair}.}
Fix \(0<\alpha<\beta<1\). We construct a conservative driftless subordinator \(S\) with a strictly positive smooth L\'evy density \(j\), finite first moment, and constants \(c,C>0\) such that
\begin{equation}\label{ty:scope}
            c x^{-1-\alpha}\le j(x)\le Cx^{-1-\beta}\qquad (0<x\le1).
\end{equation}
Hu and Sun require only the bounds in \eqref{ty:scope} \cite[Definition 4.1]{HS16}. Here the background density attains the lower order between successive bumps, and the peaks of the bumps attain the upper order. Once the density is constructed, we prove that \(S\) fails \(\HH\) by estimating the Fourier energy of a singular continuous probability measure.

\typesub{Frequencies, jump sizes and smoothing widths}
Put \(\tau=\alpha\), and first consider \(w_0=1/\tau>1\). For \(w>1\) and \(h>0\) write
\[
 g(w,h)=\frac{1+wh}{w(1+h)},\qquad
 \rho(w,h)=\frac{g(w,h)}{1+\beta-g(w,h)},\qquad
 u(w,h)=\max\left(0,\frac{1+(2-w)h}{1+h}\right).
\]
Choose \(h>0\) sufficiently small that \(g(w_0,h)<\beta\) and \(\rho(w_0,h)<\tau\). At \(h=0\), \(g(w_0,0)=\tau\) and \(\tau/(1+\beta-\tau)<\tau\), so this is possible. Explicitly, \(h=\alpha(\beta-\alpha)/[2(1-\alpha\beta)]\) works because \(\rho(w_0,h)<\alpha\) is equivalent to \(h(1-\alpha\beta)<\alpha(\beta-\alpha)\). For this fixed positive \(h\), \(u(w_0,h),1-w_0h,(1+h)^{-1}\) are all strictly smaller than \(1=w_0\tau\). By continuity take \(w<w_0\) sufficiently close to \(w_0\), with \(1/\beta<w<w_0\), so that \(g=g(w,h)<\beta\), \(\rho=\rho(w,h)<\tau\), and \(w\tau>(1+h)^{-1}\). With \(u=u(w,h)\), set \(v=(1+2w\tau)/3\). Then
\begin{equation}\label{ty:choice}
       \max\{u,1-wh\}<w\tau<1,\qquad \max\{w\tau,(1+h)^{-1}\}<v<(2+w\tau)/3<1 .
\end{equation}
The constants may depend on the prescribed pair.

Take a fixed positive integer \(K\) so large that \(K(w-1)>10\). Define
\begin{align}
 b_1&=1,\qquad m_n=2^{\lceil h\log_2 b_n\rceil+Kn},\qquad b_{n+1}=m_n b_n,\notag\\
 q_n&=2^{\lceil w\log_2 b_n\rceil},\qquad L_n=m_n2^{4n},\qquad
 d_n=b_n/q_n,\qquad x_n=q_{n+1}^{-1},\notag\\
 A_n&=q_{n+1}(d_n-d_{n+1}),\qquad
 \epsilon_n=\min\{x_n/4,A_n x_n^{1+\beta}\}. \label{ty:seq}
\end{align}
We write \(\lceil u\rceil\) for the smallest integer at least \(u\) and \(\lfloor u\rfloor\) for the largest integer at most \(u\). Here \(b_n\) and \(q_n\) are powers of two and \(q_n\) divides \(q_{n+1}\). Rounding gives \(\tfrac12m_n^w\le q_{n+1}/q_n\le2m_n^w\). Hence \(d_{n+1}/d_n\le 2m_n^{1-w}<1\) and \(q_{n+1}/q_n>4L_n\). Also \(\log b_n/n\to\infty\), since \(\log_2 b_{n+1}\ge(1+h)\log_2 b_n+Kn\). Consequently,
\[
 m_n=b_n^{h+o(1)},\quad q_n\asymp b_n^w,\quad
 d_n\downarrow0,\quad A_n=q_{n+1}^{g+o(1)},\quad
 \sum_{n\ge1} A_nx_n=d_1.
\]
All \(o(1)\) exponents below are deterministic and tend to zero with the level \(n\). Their bounds are uniform over the digits at that level.

Let \(\varphi\) be any nonnegative smooth probability density compactly supported in \((0,1)\). Put
\begin{equation}\label{ty:density}
 j(x)=e^{-x}x^{-1-\tau}
    +\sum_{n\ge1}\frac{A_n}{\epsilon_n}
                     \varphi\!\left(\frac{x-x_n}{\epsilon_n}\right),
 \qquad x>0 .
\end{equation}
The bumps are disjoint and locally finite. Since \(g<\beta\), eventually \(\epsilon_n=A_nx_n^{1+\beta}\). Each bump then has height at most \(\|\varphi\|_\infty x_n^{-1-\beta}\) on \((x_n,5x_n/4)\). The finitely many other heights only change the constant in \eqref{ty:scope}. In gaps the density equals \(e^{-x}x^{-1-\alpha}\). Fix \(u_0\in(0,1)\) with \(\varphi(u_0)>0\). At \(x=x_n+u_0\epsilon_n\) the density is comparable to \(x^{-1-\beta}\). Thus both endpoint orders are attained on sequences decreasing to zero. The total first moment of the bumps is at most \(5d_1/4\), and the background has finite first moment and infinite activity.

Write \(B_0\) for the background process in this proof. At large \(z=|\xi|\) its exponent satisfies
\begin{equation}\label{ty:floor}
                c z^\tau\le\re\psi_{B_0}(\xi)\le|\psi_{B_0}(\xi)|\le C z^\tau.
\end{equation}
For the lower bound, integrate \(1-\cos(zx)\) over \(1/(2z)\le x\le 1/z\). Integrating \(2\wedge zx\) with a cut at \(1/z\) gives the upper bound. This proves the global sector inequality for \(B_0\), and gives the transition and resolvent densities of \(S\) by Fourier inversion and time integration. Let \(\psi_a(\xi)=\sum_s A_s(1-e^{i\xi x_s})\) be the atomic exponent and \(\psi\) the full exponent in \eqref{ty:density}. The cost of smoothing the atoms is at most \(2\sum_s A_s\min(1,|\xi|\epsilon_s)\). The series \(\sum_s A_s\epsilon_s^\tau\) is finite because the exponent of \(q_{s+1}\) in its summand is at most
\[
       (1+\tau)g-\tau(1+\beta)+o(1)<0
\]
by \(\tau>\rho\). It follows from \eqref{ty:floor} and the smoothing bound that
\begin{equation}\label{ty:smooth}
                |\psi(\xi)-\psi_a(\xi)|\le C(1+|\xi|^\tau).
\end{equation}

\typesub{Frequency windows and the size of the exponent}
For a finitely supported integer vector \(\ell\) with \(|\ell_s|<L_s\), put
\[
 Q(\ell)=\sum_s q_s\ell_s,\qquad k(\ell)=\sum_s b_s\ell_s,\qquad
 I_\ell=[2\pi Q(\ell)-1,2\pi Q(\ell)+1].
\]
The integer \(Q(\ell)\) locates the window. The integer \(k(\ell)\) will give the linear part of the exponent at its center. We identify vectors up to trailing zeros. Write \(P_n=\sum_{s\le n}q_sL_s\) and \(T_n=\sum_{s\le n}b_sL_s\), with \(P_0=T_0=0\). Successive terms in these sums at least double, so \(P_n\le2 q_nL_n\) and \(T_n\le2b_nL_n\). The separation \(2P_{n-1}<q_n\) implies that distinct vectors have different integer \(Q\)'s. Thus the windows are disjoint. On a window of last nonzero index \(n\), \(|\xi|\ge c q_n\) for all sufficiently large \(n\).

At the \(s\)-th atom the digits with indices past \(s\) have phase a multiple of \(2\pi\). Writing \(Q_{\le s}=\sum_{i\le s}q_i\ell_i\), we obtain the exact linear part
\[
       \sum_s A_s x_s Q_{\le s}=\sum_i q_i\ell_i d_i=k(\ell).
\]
Since \(Q_{\le s}=Q(\ell)\) for \(s\ge n\) and \(\sum_{s\ge n}A_s x_s^2\le x_n\sum_{s\ge n}A_s x_s=x_n d_n\), the inequality \(|1-e^{it}+it|\le t^2/2\) gives
\[
  |\psi_a(2\pi Q)+2\pi i k|
     \le 2\pi^2\!\left(\sum_{s<n} A_s x_s^2 Q_{\le s}^2+x_n d_n Q^2\right).
\]
Each term with \(s<n\) is \(O(b_s L_s^2 m_s^{-w})\), by \(P_s\le2q_sL_s\) and \(q_s/q_{s+1}\le 2m_s^{-w}\). The sum of the terms before \(n\) is at most \(b_n^{u+o(1)}\). In fact the summand is at most \(b_s^{1+(2-w)h+o(1)}\), and \(\log b_{n-1}/\log b_n\to1/(1+h)\). When the displayed exponent is nonpositive, the finite early terms and factor \(n\) cost at most \(b_n^{o(1)}\).

From \(T_{n-1}/b_n\le 2\,2^{4(n-1)}\) it follows that
\[
 |\ell_n|\le |k|/b_n+2\,2^{4(n-1)},\qquad
 |Q|\le Cq_n\bigl(|k|/b_n+2^{4n}\bigr).
\]
The finite first moment bounds the change of \(\psi_a\) within a unit window by \(d_1\). With \(B=b_n\), \(m=m_n\), and \(U=2^{4n}+|k|/B\), the preceding estimates and \eqref{ty:smooth} give
\begin{equation}\label{ty:digitbound}
 \sup_{\xi\in I_\ell}|\psi(\xi)+2\pi i k|
 \le B^{u+o(1)}+C Bm^{-w}U^2+C B^{w\tau} U^\tau,\qquad
 \inf_{\xi\in I_\ell}\re\psi(\xi)\ge cB^{w\tau}.
\end{equation}
The lower bound is \eqref{ty:floor}. When \(|k|\le B\), the right side of the first bound is \(B^{w\tau+o(1)}\) by \eqref{ty:choice}. For \(B<|k|\le T_n\le2Bm\,2^{4n}\), its ratio to \(|k|\) tends uniformly to zero. Indeed \(U\le(1+2^{4n})|k|/B\), and the three ratios are bounded by \(B^{u-1+o(1)}\), \(m^{1-w}B^{o(1)}\), and \(B^{w\tau-1+o(1)}\). In particular \(|\im\psi|\ge\pi|k|\) there for all large \(n\). Keeping the dependence on \(k\) in \eqref{ty:digitbound} permits narrow choices of \(\beta-\alpha\).

\typesub{A probability measure and the last-digit cancellation estimate}
We construct \(\nu\) as in \cite[Sections 4--5]{First}, using the sequences \eqref{ty:seq}. Several windows can have the same \(k(\ell)\), so we shall need their combined Fourier weight. Write \(\operatorname{sinc}(t)=\sin(\pi t)/(\pi t)\), with value one at zero. On the unit circle convolve the density \(m_s\mathbf1_{[-1/(2m_s),1/(2m_s)]}\) with the Fej\'er kernel having multiplier \((1-|\ell|/L_s)_+\). The resulting polynomial \(f_s\) is nonnegative of mean one with coefficients
\[
     c_s(\ell)=(1-|\ell|/L_s)_+\operatorname{sinc}(\ell/m_s).
\]
Let \(H(t)=(1-|t|)_+\) and let \(g_0(x)=(1-\cos x)/(\pi x^2)\), continuously extended at zero, so \(\widehat g_0=H\). The measures
\[
               g_0(x)\prod_{s\le N}f_s(q_sx)\,dx
\]
are probabilities by the disjointness of windows. Their Fourier transforms are sums of translates of \(H\) with coefficients \(\prod c_s(\ell_s)\), and stabilize on each compact set as \(N\to\infty\). Indeed a last index \(n\) forces \(|Q|\ge q_n-P_{n-1}\). L\'evy's continuity theorem gives a positive probability \(\nu\) whose transform vanishes off the windows and satisfies
\begin{equation}\label{ty:weights}
          \int_{I_\ell}|\widehat\nu(\xi)|^2\,d\xi=\tfrac23 p(\ell),
                   \qquad p(\ell)=\prod_s |c_s(\ell_s)|^2 .
\end{equation}
Let \(S_s=\sum_\ell |c_s(\ell)|^2\). For \(a\in\R\), the \(t\)-th Fourier coefficient of \(x\mapsto e^{-2\pi i a x}\) on \([-1/2,1/2]\) is \(\operatorname{sinc}(t+a)\). Since the exponential has modulus one, Parseval's identity gives \(\sum_{t\in\mathbb Z}\operatorname{sinc}(t+a)^2=1\). Taking \(a=r/m_s\) bounds the sum of \(|c_s(\ell)|^2\) over each residue class \(r\) modulo \(m_s\) by one. Thus \(S_s\le m_s\). On \(|\ell|\le m_s4^s\) the Fej\'er factor is at least \(1-4^{-s}\), and the omitted sinc-square tail is at most \(2m_s4^{-s}/\pi^2\). Thus \(\prod_{s\le n}S_s\ge c_0 b_{n+1}\) for fixed \(c_0>0\), by the positive infinite product. Also \(\sum_{|\ell|\le m_s/4}|c_s(\ell)|^2\ge c_1m_s\), since both factors are bounded below throughout this range.

Each residue of \(\sum_{s\le n}b_s\ell_s\) modulo \(b_{n+1}\) carries weight at most one. In fact, once the digits through \(s-1\) are fixed and compatible with the target residue, subtracting their weighted sum from the target and dividing by \(b_s\) determines the next digit modulo \(m_s\). The total squared weight in that residue class is at most one. Iterating from \(b_1=1\) proves the assertion. In particular the weight \(W_n(k)\) of vectors ending at \(n\) with fixed integer \(k(\ell)=k\) is at most one.

\begin{lemma}[Last-digit cancellation]\label{l:cancel}
Fix a level \(n\ge2\), write \(B=b_n\), and let \(J\ge0\). If \(\delta=(J+T_{n-2})/B\le1/2\), then
\[
      W_n(k)\le \frac{4\pi^2}{3}\,\delta^2
      \qquad (k\in\mathbb Z,\ |k|\le J).
\]
\end{lemma}
\begin{proof}
Fix the digits through \(n-2\) and let \(a_0\) be their partial digit sum. Only prefixes with \(a_0\equiv k\pmod{b_{n-1}}\) contribute. Their total weight is at most one by the residue bound above. For a fixed last digit \(l=\ell_n\ne0\), the penultimate digit is determined by
\[
       \frac{\ell_{n-1}}{m_{n-1}}=\frac{k-a_0}{B}-l.
\]
The first term on the right has modulus at most \(\delta\). The sine in the sinc numerator has modulus at most \(\pi\delta\), while the denominator has modulus at least \(\pi |l|/2\). Thus the penultimate coefficient has modulus at most \(2\delta/|l|\). The last coefficient has modulus at most one. Squaring and summing over \(l\ne0\) gives \(4\delta^2\sum_{l\ne0}l^{-2}=4\pi^2\delta^2/3\).
\end{proof}

For the two-power construction take \(J_n=\lfloor B^v\rfloor\) and \(\delta_n=(J_n+T_{n-2})/B\). Since \(T_{n-2}\le2b_{n-1}2^{4(n-2)}=B^{1/(1+h)+o(1)}\) and \(v>1/(1+h)\), we have \(\delta_n=O(B^{v-1})\). Lemma~\ref{l:cancel} gives, for all large \(n\),
\begin{equation}\label{ty:cancel}
             W_n(k)\le (4\pi^2/3)\delta_n^2\qquad (|k|\le J_n).
\end{equation}

\typesub{Finite initial energy and positive limiting energy}
Use \(K_\lambda=(\lambda+\re\psi)/|\lambda+\psi|^2\) and \(E_\lambda(\nu)=\int K_\lambda|\widehat\nu|^2\). At level \(n\), for \(|k|\le J_n\) we have \(K_1\le C B^{-w\tau}\), and \eqref{ty:cancel} bounds the total energy in these windows by
\[
                       C B^{3v-2-w\tau}.
\]
For \(J_n<|k|\le B\), \eqref{ty:digitbound} gives \(|\im\psi|\ge\pi |k|\) eventually since \(v>w\tau\). The numerator of \(K_1\) is \(O(B^{w\tau+o(1)})\). Using \(W_n(k)\le1\), this range costs at most \(B^{w\tau-v+o(1)}\).

For \(B<|k|\le T_n\) the imaginary lower bound following \eqref{ty:digitbound} applies. Since the target \(-2\pi ik\) is imaginary, that same error bound controls the real numerator in \(K_1\), up to adding one. Sum over positive and negative \(k\) with weights at most one. The early-error term costs \(B^{u-1+o(1)}\). The quadratic term, after division by \(k^2\), is at most \(B^{-1+o(1)}m^{-w}\) per integer. There are at most \(BmB^{o(1)}\) integers up to constants. The last term is bounded using \(\sum_{k>B}k^{\tau-2}=O(B^{\tau-1})\), since \(\tau<1\). In total this range costs at most
\[
          B^{u-1+o(1)}+m^{1-w}B^{o(1)}+B^{w\tau-1+o(1)} .
\]
Every power in the three ranges is strictly negative by \eqref{ty:choice} and \(m=B^{h+o(1)}\). Each is summable in \(n\) because \(\log b_n\) grows at least geometrically. The finitely many initial levels have finitely many windows. This proves \(E_1(\nu)<\infty\).

At \(\lambda=b_n\) allow arbitrary digits through \(n-2\), take \(|\ell_{n-1}|\le m_{n-1}/4\), and set all later digits to zero. On this family \(|k|\le T_{n-2}+b_n/4\le b_n/2\) eventually. On each window with last index \(i\le n-1\), \eqref{ty:digitbound} and its two regimes give \(|\psi|\le C(|k|+b_i)\le C'b_n\), with a constant also covering the fixed central window and the finitely many initial levels. Hence \(K_{b_n}\ge c/b_n\). The product estimate through \(n-2\) and the restricted last digit give total weight at least \(c_0c_1 b_n\). Equation~\eqref{ty:weights} now yields
\[
       \liminf_{n\to\infty}E_{b_n}(\nu)>0 .
\]
Since \(\nu\) is positive, its energies have a full limit \cite[Theorem 1]{Rao}. The necessary direction of the energy criterion \cite[Theorem 5.1]{HSZ} gives failure of \(\HH\). A proof of this direction using Rao's theorem and the regularity theorem of Blumenthal and Getoor \cite[Chapter~VI, Theorem~(4.9)]{BG} is given in \cite[Proposition~2.1]{First}. The construction above uses the digit method of \cite{First} and gives the positive energy bound for the present process.

The probability \(\nu\) is singular continuous. Its Fourier transform at \(2\pi q_n\) equals \(c_n(1)\to1\). By the Riemann--Lebesgue lemma the Fourier transform of its absolutely continuous part tends to zero. The transform of its singular part therefore tends to one along the same sequence. Since its modulus is bounded by the mass of the singular part, that mass is one. On \([-\pi q_{n+1},\pi q_{n+1}]\) only windows through \(n\) contribute for large \(n\), and their total Fourier mass is at most \((2/3)b_{n+1}\). Since \(b_{n+1}/q_{n+1}\to0\), the centered mean squared transform tends to zero on this sequence. Integrating \(e^{i\xi(x-y)}\) and applying dominated convergence identifies its full limit with the squared atomic masses summed over the atoms. Thus \(\nu\) has no atoms. This completes the proof of Theorem~\ref{th:pair}.

\typesub{Splitting the counterexample inside the same two powers}\label{sub:splitpowers}
\begin{proof}[Proof of Theorem~\ref{th:opening} for the prescribed powers]
The background in \eqref{ty:density} satisfies the sector bound, has densities at every positive time, and has \(\log a_{B_0}(R)=\tau\log R+O(1)\). Apply the shell construction to its bump measure. Choose every cutoff in a gap, sufficiently far down that the assigned shell contains at least one whole bump. For every label \(i\), \(w_i e^{-x}x^{-1-\tau}\) plus the assigned bumps is strictly positive and smooth. Each nonempty scalar subsum satisfies the two bounds \eqref{ty:scope}. In the gaps its density equals \(w_I e^{-x}x^{-1-\tau}\), where \(w_I=\sum_{i\in I}w_i>0\). Since each label recurs infinitely often, the subsum contains infinitely many whole bumps whose peaks attain the upper order. Its background gives infinite activity and smooth positive-time densities with all derivatives bounded, by \eqref{ty:floor} and Fourier inversion. Time integration gives the resolvent densities. Proposition~\ref{p:familysplit} gives \(\HH\) for every nonempty proper scalar subsum and every finite proper coordinate vector. The full sum fails \(\HH\) by the energy obstruction just proved, and the full vector for a finite family fails it by projection on the diagonal. Domination by the full Lévy measure gives a finite first moment for each subsum and pathwise convergence in the countable construction as before.
\end{proof}

The same measure \(\nu\) also distinguishes the full sum from each proper subsum at every fixed energy parameter. Put \(H_n=1+2\pi P_n\). For a nonempty proper \(I\), take \(R\) from the subsequence given by \eqref{e:protected}, with \(H_n\le R<H_{n+1}\). The complete last-\(n\) windows have Fourier mass \(\tfrac23(\prod_{j<n}S_j)(S_n-1)\gtrsim b_{n+1}\). On them \(|\xi|\gtrsim q_n\), \(\log R=O(\log b_n)\) and
\[
 \re\psi_I(\xi)\gtrsim_I|\xi|^\tau,\qquad
 |\psi_I(\xi)|\le w_I|\psi_{B_0}(\xi)|+2D_{\eta_I}(R)
                        \lesssim_I |\xi|^\tau+\log R\lesssim_I|\xi|^\tau .
\]
For each fixed \(q>0\) this gives \(K_q^I\gtrsim_{I,q} H_n^{-\tau}\). Hence
\[
     E_q^{X_I}(\nu)\gtrsim_{I,q} b_{n+1}H_n^{-\tau}
             = b_n^{\,1+h-(w+h)\tau+o(1)}\longrightarrow\infty ,
\]
since \(1-w\tau+h(1-\tau)>0\). For the full sum \(E_q(\nu)\le\max(q,q^{-1})E_1(\nu)<\infty\). Finally if \(2\pi q_n\le R<2\pi q_{n+1}\), the single digit \(\ell_n=1\) has \(k=b_n\). Equation~\eqref{ty:digitbound} gives \(\psi(2\pi q_n)=-2\pi i b_n+o(b_n)\), whereas the protected exponent there is \(O_I(q_n^\tau+\log R)=o(b_n)\). The imaginary part of the complement divided by \(1+\re\psi\) is unbounded. Swapping the two groups proves that both hypotheses (ii) and (iii) of \cite[Theorem 4.1]{HS18} fail in each ordering. Since \(\re\psi_I\le\re\psi_S\), each proper component group also fails the constant sector condition while satisfying \(\HH\).

\logintro
\noindent\textit{Proof of Theorem~\ref{th:logs}.}
Fix \(0<\alpha<1\). We first take \(l=0\), so that for some \(c,C>0\) and all sufficiently small \(x>0\),
\begin{equation}\label{lo:cap}
       c x^{-1-\alpha}\le j(x)\le C x^{-1-\alpha}\{\log(e/x)\}^P .
\end{equation}
We prove the sufficient condition first. The counterexamples constructed next have jump index \(\alpha\). If \(\Phi\) denotes the Laplace exponent, both \(\log\Phi(z)/\log z\) and \(\log(\re\psi(z))/\log z\) tend to \(\alpha\).

\logsub{A range in which every such process satisfies Hunt's hypothesis}
Assume \eqref{lo:cap} and \(0\le P\le2-\alpha\). Put \(z=|\xi|\ge2\), \(A=1+\re\psi(\xi)\), \(b=\im\psi(\xi)\), and \(L=(\log(ez))^P\). The stable lower density gives \(A\gtrsim z^\alpha\). Integrating \(2\wedge zx\) gives the upper bound \(A\lesssim z^\alpha L\). To balance the two contributions to the sine integral below, we split it at
\[
             r=\left(\frac{A}{z^2 L}\right)^{1/(2-\alpha)} .
\]
Then \(c z^{-1}L^{-1/(2-\alpha)}\le r\le C z^{-1}\), so \(\log(e/r)\asymp\log(ez)\). The first moment below \(r\) is \(O(r^{1-\alpha}L)\), and the mass above \(r\) is \(O(r^{-\alpha}L)\), including the finite mass away from zero. Both estimates follow by applying Karamata's integral theorem to the logarithmic upper bound after the substitution \(u=1/x\) \cite[Theorem~1.5.11]{BGT}. Using \(|\sin u|\le |u|\) below \(r\), and \(\sin^2u\le2(1-\cos u)\) and Cauchy--Schwarz above it, gives
\[
 |b|\lesssim zL r^{1-\alpha}+\sqrt{AL}\,r^{-\alpha/2},
 \qquad
 \frac{|b|}{A}\lesssim
        \left(\frac{z^\alpha L}{A}\right)^{1/(2-\alpha)}
        \lesssim (\log(ez))^{P/(2-\alpha)}.
\]
Since \(A\gtrsim z^\alpha\), one may replace \(\log(ez)\) in the last bound by \(C\log(eA)\). The lower bound on the real part gives densities at every positive time by Fourier inversion. Rao's increasing-function test \cite[Theorem 2]{Rao} applies because \(\int^\infty du/[u(\log(eu))^{P/(2-\alpha)}]=\infty\). In particular it applies at the endpoint \(P=2-\alpha\). Hu, Sun and Zhang \cite[Section~3.3(ii)]{HSZ} proved \(\HH\) in the case \(P=1\) of \eqref{lo:cap}. Their bounds on the L\'evy measure also allow finite-measure perturbations.

\logsub{A finite logarithmic exponent allowing failure}
Put \(W=1/\alpha\), take an integer \(K\ge20+20/(W-1)\), and take a positive integer \(P\) such that
\begin{equation}\label{lo:pchoice}
              \alpha P>(1+\alpha)\{K(W-1)+12\}+2 .
\end{equation}
We construct a counterexample satisfying \eqref{lo:cap} with the regularity and energy properties of Theorem~\ref{th:pair}. Its density attains the lower order between bumps and the logarithmic upper order inside them. It also obeys \eqref{lo:cap} for every larger \(P\).

Let \(t_n=n+n_0\) for an integer \(n_0\) chosen sufficiently large. Replace the frequency sequences in \eqref{ty:seq} by
\begin{align*}
  m_n&=2^{\lceil K\log_2 t_n\rceil},\quad b_1=1,\quad b_{n+1}=b_nm_n,
           \quad L_n=m_n t_n^4,\\
  q_n&=2^{\lceil W\log_2 b_n\rceil-
              \lfloor(12/\alpha)\log_2(t_n/t_1)\rfloor}.
\end{align*}
Then \(q_1=1\), \(q_n^\alpha\asymp b_n t_n^{-12}\), and \(q_{n+1}/q_n\asymp m_n^W\). In fact rounding produces only fixed factors, and \((t_{n+1}/t_n)^{12/\alpha}\to1\). Increase \(n_0\) so the ratios exceed \(4L_n\) at all levels. Divisibility follows since the frequencies are powers of two. Also \(\log q_n\asymp n\log n\) for large \(n\), by summing \(\log m_j=K\log t_j+O(1)\).

Keep \(d_n=b_n/q_n\), \(x_n=1/q_{n+1}\), \(A_n=q_{n+1}(d_n-d_{n+1})\) and use
\[
 \epsilon_n=\min\left\{x_n/4,\
                \frac{A_n x_n^{1+\alpha}}{\{\log(e/x_n)\}^P}\right\}.
\]
Here \(d_n\downarrow0\), \(A_n\asymp b_n m_n^W\), and
\(A_n x_n^\alpha\asymp t_n^{K(W-1)+12}\). By \eqref{lo:pchoice}, the second width is eventually the smaller one, and
\[
  \sum_n A_n\epsilon_n^\alpha
    \ \le\ \sum_n\frac{(A_nx_n^\alpha)^{1+\alpha}}
                           {\{\log(e/x_n)\}^{\alpha P}}<\infty .
\]
Thus the density \eqref{ty:density}, with \(\tau=\alpha\), obeys \eqref{lo:cap} and the smoothing error is \(O(1+z^\alpha)\). The disjoint bumps still have total first moment at most \(5d_1/4\). The background gives infinite activity, bounded smooth densities with bounded derivatives at every positive time, and Lebesgue resolvent densities. In particular \(\int_0^1x^p j(x)dx\) is finite for every \(p>\alpha\) and infinite for \(p\le\alpha\). The same integral bounds using \(1-e^{-zx}\asymp1\wedge zx\) give \(cz^\alpha\le\Phi(z)\le C z^\alpha(\log(ez))^P\). Also \(c z^\alpha\le\re\psi(z)\le |\psi(z)|\le C z^\alpha(\log(ez))^P\) at large \(z\).

Use the windows, coefficients and probability measure in \eqref{ty:weights} with the new sequences. For the product lower bound restrict to \(|\ell|\le m_s t_s^2\). The Fej\'er multiplier and the omitted sinc-square tail each give a summable relative error \(O(t_s^{-2})\). Finitely many initial positive factors only change the constant. The residue bound \(W_n(k)\le1\) and the last-digit cancellation argument are unchanged.

To check the exponent on every window, put \(B=b_n\), \(m=m_n\), \(t=t_n\), and \(U=t^4+|k|/B\). The prefix sums still obey \(P_s\le2q_sL_s\), \(T_s\le2b_sL_s\). The Taylor and smoothing calculations giving \eqref{ty:digitbound} now read
\begin{align}
 \sup_{I_\ell}|\psi+2\pi ik|
      &\le C B\{t^{-K(W-1)+8}+m^{-W}U^2+t^{-12}U^\alpha\},\notag\\[-2pt]
       \inf_{I_\ell}\re\psi&\ge c B t^{-12}. \label{lo:error}
\end{align}
Indeed a Taylor summand with \(s<n\) is \(O(b_s t_s^{K(2-W)+8})\). The sum is bounded by a constant times its last term because the ratio of successive \(b_s\)'s grows as \(t_s^K\), while successive ratios of a fixed power of \(t_s\) tend to one. Substituting \(b_{n-1}=B/m_{n-1}\) gives the first bound. For \(s\ge n\), the total squared-jump weight is at most \(x_n d_n\), and \(|Q|\le Cq_n U\). The smoothing and stable term is \(O(q_n^\alpha U^\alpha)\). The unit-window variation costs a fixed constant, absorbed for large \(n\).

Let \(H=\min\{K(W-1)-8,12-4\alpha\}>8\). For \(|k|\le B\), the error in \eqref{lo:error} is \(O(Bt^{-H})\). Put \(J=\lfloor B t^{-5}\rfloor\). For \(n\ge2\), \(T_{n-2}/B=O(t^{4-K})\) and so \((J+T_{n-2})/B=O(t^{-5})\). Lemma~\ref{l:cancel} with this \(J\) gives \(W_n(k)=O(t^{-10})\) at \(|k|\le J\). Its energy contribution is at most \(C(Bt^{-5})t^{-10}(t^{12}/B)=O(t^{-3})\). On \(J<|k|\le B\) the imaginary part has modulus at least \(\pi |k|\) eventually. The energy contribution is at most \(CBt^{-H}\sum_{k>J} k^{-2}=O(t^{5-H})\).

On \(B<|k|\le T_n\le2Bm t^4\), use \(U\le 2t^4 |k|/B\) in \eqref{lo:error}. The three error-to-\(|k|\) ratios tend uniformly to zero. In particular the quadratic term is \(O(m^{1-W}t^{12})\) and the stable term is \(O(t^{-12+4\alpha})\). The real numerator \(1+\re\psi\) is bounded by one plus the same error. Summing after division by \(k^2\) costs
\[
       O\bigl(t^{-K(W-1)+8}+m^{1-W}t^{12}+t^{-12+4\alpha}\bigr).
\]
For the last term use \(\sum_{k>B}k^{\alpha-2}=O(B^{\alpha-1})\). All three ranges are summable, proving \(E_1(\nu)<\infty\). On the restricted digits through \(n-1\), \(|k|\le b_n/2\) eventually, \(|\psi|\le C b_n\) and the weight is \(\gtrsim b_n\), exactly as in the preceding proof. Hence \(\lim_{\lambda\to\infty}E_\lambda(\nu)>0\). The proof of singular continuity also applies, by \(b_{n+1}/q_{n+1}\to0\). The positive-measure energy criterion proves failure of ordinary \(\HH\).

For the shell partition of this example all nonempty subsums retain the lower power and the logarithmic cap. By assigning at least one whole bump at each visit, each attains the upper order along a sequence. For each proper group \(I\) considered above, the windows with last nonzero digit at \(n\) now give an energy lower bound proportional to
\[
       \frac{b_{n+1}}{(q_n L_n)^\alpha}
           \asymp t_n^{12-4\alpha+K(1-\alpha)}\longrightarrow\infty .
\]
Here \(\log R=O(n\log n)\) when \(1+2\pi P_n\le R<1+2\pi P_{n+1}\), so the perturbation bound \(O(\log R)\) is absorbed by the stable lower power. At \(2\pi q_n\), \eqref{lo:error} gives the full exponent \(-2\pi i b_n+o(b_n)\), whereas the protected component has size \(O_I(q_n^\alpha+\log R)=o(b_n)\) when \(2\pi q_n\le R<2\pi q_{n+1}\). This proves the same energy separation and failure of the imaginary-part bound for both orders of each bipartition.
\logsub{A smaller explicit exponent for counterexamples}
The same construction works, for every fixed \(0<\alpha<1\), whenever
\begin{equation}\label{lo:optimized}
 P>P_0(\alpha)=\frac{(1+\alpha)\left[2+\tfrac32\alpha+
        \max\{4+\tfrac12\alpha,(1/\alpha-1)(2+\tfrac12\alpha)\}\right]+1}{\alpha}.
\end{equation}
For example \(P_0(1/2)=23\), while \(P\le3/2\) guarantees \(\HH\) at \(\alpha=1/2\). The centered construction below improves the negative bound at that order to \(P>8\).

To obtain \eqref{lo:optimized}, we replace the multiplier length \(L_n/m_n\) by \(\lceil t_n^a\rceil\), \(a>1\), the exponent 12 in \(q_n^\alpha\asymp b_n t_n^{-12}\) by \(D>0\), and the exponent 5 in the cutoff by \(s>0\). The relative deficit of the full coefficient sum \(S_n/m_n\) is \(O((1+\log M)/M)\) when \(M=L_n/m_n\ge2\). The tail \(|l|>L_n\) has sinc-square sum \(O(m_n^2/L_n)\). For \(|l|\le L_n\) the squared multiplier costs at most \(2|l|/L_n\). Sum it first on \(|l|\le m_n\), then with \(\operatorname{sinc}(l/m_n)^2\le(m_n/(\pi l))^2\) up to \(L_n\). Dividing by \(m_n\) gives the stated bound. For \(a>1\) it is summable over \(n\).

With \(W=1/\alpha\) and \(G_0=K(W-1)\), sufficient strict inequalities are
\[
 \begin{gathered}
 3s>D+1,\qquad D-a\alpha>s+1,\qquad
 G_0>2a+s+1,\qquad G_0>3a+1,\\[-2pt]
 K>a+s,\qquad \alpha P>(1+\alpha)(D+G_0)+1 .
 \end{gathered}
\]
Indeed \(T_{n-2}/b_n=O(t_n^{a-K})\), and the small and middle energy bounds have powers \(D-3s\) and \(s-\min\{G_0-2a,D-a\alpha\}\). Above \(b_n\) the three powers are \(2a-G_0,3a-G_0,a\alpha-D\). All are less than \(-1\). The last inequality gives summable smoothing because \(A_nx_n^\alpha\asymp t_n^{D+G_0}\). At a fixed energy parameter the lower bound for a protected group has power \(D-a\alpha+K(1-\alpha)>0\). All positivity and limiting-energy estimates still apply.

Take \(D=2+3a\alpha/2+\varepsilon\) and \(s=1+a\alpha/2+2\varepsilon/3\). Choose \(G_0>\max\{2a+s+1,3a+1,(W-1)(a+s)\}\) and set \(K=G_0/(W-1)\). Let \(a\downarrow1\), \(\varepsilon\downarrow0\) and the surplus in \(G_0\) decrease to zero. For every strict inequality \eqref{lo:optimized} the parameters can be fixed to give strict margins throughout. The ceiling in \(m_n\) permits real \(K>0\).

\logsub{The exponent for Rao's test is sharp}
For each \(P>2-\alpha\), a smooth density satisfying \eqref{lo:cap} can give a process which satisfies \(\HH\) while failing Rao's increasing-function condition. Let
\[
  z_n=\exp(2^n),\quad
  F_n=(\log z_n)^{P/(2-\alpha)},\quad
  r_n=(z_n F_n)^{-1},\quad A_n=z_n^\alpha F_n^2 .
\]
Add the bumps \(A_n r_n^{-1}\varphi_0(x/r_n)\) to \(e^{-x}x^{-1-\alpha}\), where \(\varphi_0\) is a smooth probability density compactly supported in \((1/2,1)\). Discard finitely many terms to make the supports disjoint. Since \(F_n^{2-\alpha}=(\log z_n)^P\) and \(\log(e/r_n)\asymp\log z_n\), the bumps satisfy the upper bound in \eqref{lo:cap} and attain its order at \(x=u r_n\) for fixed \(u\) with \(\varphi_0(u)>0\). The lower order is attained between bumps. Their total first moment is at most \(\sum z_n^{\alpha-1}F_n<\infty\).

At frequency \(z_n\), the phases on the current bump are of order \(1/F_n\), so it contributes \(\asymp z_n^\alpha\) to \(a=\re\psi\) and \(\asymp z_n^\alpha F_n\) to \(-b=-\im\psi\). All earlier masses sum to \(o(z_n^\alpha)\) since \(z_n=z_{n-1}^2\). The later cosine terms are bounded by \(C z_n^2\sum_{j>n}z_j^{\alpha-2}=o(z_n^\alpha)\), and their sines have the same sign as the current term. The stable background has modulus \(O(z_n^\alpha)\). Thus \(1+a(z_n)\le C_0 z_n^\alpha\) and \(|b(z_n)|\gtrsim z_n^\alpha F_n\). Any increasing Rao majorant then satisfies \(f(C_0z_n^\alpha)\gtrsim F_n\). The integral of \(1/(u f(u))\) on \([C_0z_n^\alpha,C_0z_{n+1}^\alpha]\) is at most \(C 2^{n(1-P/(2-\alpha))}\), a summable bound.

To check \(\HH\) directly, set \(R_n=z_n^{3/2}\). All bumps up to \(n\) have total mass \(O(z_n^\alpha F_n^2)=o(R_n^\alpha)\). Those after \(n\) contribute at most \(R_n\sum_{j>n}A_jr_j=O(R_n z_{n+1}^{\alpha-1}F_{n+1})=o(R_n^\alpha)\) to \(D(R_n)=\int(1\wedge R_n x)\Pi(dx)\). The stable contribution is \(O(R_n^\alpha)\). Put \(R=R_n\), \(\lambda=R^\alpha\), and \(a=\re\psi\). For \(z=|\xi|\ge R\), \(a\ge c\lambda\). For \(z\le R\), splitting at \(1/R\) gives
\[
 |b(\xi)|\le zD(R)/R+\sqrt{2a(\xi)D(R)},\qquad
           b(\xi)^2\le C(1+a(\xi))\lambda .
\]
For the last inequality use \((z/R)^2\lambda\le z^\alpha\) and \(1+a(\xi)\gtrsim1+z^\alpha\). With \(A=1+a\) and \(L=\lambda+a\), the ratio \(K_\lambda/K_1\) is at most \(A/L+b^2/(AL)\) for \(z\le R\) and \(L/A\) for \(z\ge R\). Thus \(K_\lambda\le C K_1\) along \(\lambda=R_n^\alpha\). Since \(K_\lambda\le1/\lambda\), dominated convergence gives \(E_{R_n^\alpha}(\nu)\to0\) for every finite positive \(\nu\) of finite \(1\)-energy. The background gives resolvent densities. By \cite[Theorem~1]{Rao} the full limit exists and hence equals zero, so \cite[Theorem~5.1]{HSZ} gives \(\HH\). This proves sharpness of \(P=2-\alpha\) for Rao's test in \eqref{lo:cap}. The exact threshold for \(\HH\) remains open.

\logsub{An integral criterion for an increasing upper envelope}
Let \(F\ge1\) be eventually nondecreasing on \([1,\infty)\) with \(F(t)=t^{o(1)}\), which means \(\log F(t)/\log t\to0\). Extend it monotonically over a bounded initial interval if necessary. In \eqref{lo:cap} replace \(\{\log(e/x)\}^P\) by \(F(1/x)\). Then every such driftless subordinator satisfies Rao's increasing-function condition if and only if
\begin{equation}\label{lo:general}
            \int^{\infty}\frac{dt}{t\, F(t)^{1/(2-\alpha)}}=\infty .
\end{equation}
In the convergent case there is an example satisfying \(\HH\) for which every candidate Rao majorant has finite integral.

For sufficiency write \(E=F(z^4)\), \(r=z^{-1}E^{-1/(2-\alpha)}\), \(a=\re\psi\), and \(A=1+a\), for large \(z=|\xi|\). Then \(z^{-3/2}\le r\le z^{-1}\) eventually. Above \(z^{-4}\) and below any fixed small cutoff, the upper multiplier is at most \(E\). Below \(z^{-4}\) use \(F(1/x)\lesssim x^{-(1-\alpha)/2}\), giving a contribution to the first moment of order \(z^{-2(1-\alpha)}\). Consequently
\[
      M_1(r)=\int_{(0,r]}x\Pi(dx)\lesssim Er^{1-\alpha},
      \qquad N(r)=\Pi((r,\infty))\lesssim Er^{-\alpha}.
\]
The same sine split gives \(|\im\psi|\le z M_1(r)+\sqrt{2aN(r)}\). Dividing by \(A\gtrsim z^\alpha\) gives \(|\im\psi|/A\lesssim E^{1/(2-\alpha)}\). Thus \(f(u)=C[1+F(C'u^{4/\alpha})^{1/(2-\alpha)}]\) is a valid increasing majorant after increasing the constants. The power substitution in Rao's integral gives divergence precisely when \eqref{lo:general} holds. In particular the positive conclusion includes the critical iterated logarithm \(F(t)=[\log t\log\log t]^{2-\alpha}\) for large \(t\).

For necessity, suppose the integral converges. Use the preceding smooth-bump example with \(F_n=F(z_n)^{1/(2-\alpha)}\) in place of its logarithmic power. The heights obey the cap because \(1/x\ge z_nF_n\ge z_n\) on the bump, and \(F\) is nondecreasing. The estimates at \(z_n\) used only \(F_n=z_n^{o(1)}\) and \(F_n\to\infty\), both valid here. Since the integral on \([z_{n-1},z_n]\) is at least \(2^{n-1}/F_n\), one has \(\sum_n 2^n/F_n<\infty\). This bounds the integral for every Rao majorant from above, as in the logarithmic example. At \(R_n=z_n^{3/2}\) the past mass is \(z_n^{\alpha+o(1)}\), while the future first moment is at most \(z_{n+1}^{\alpha-1+o(1)}\). The same energy estimate gives \(\HH\). Convergence in \eqref{lo:general} therefore characterizes possible failure of the test. The negative construction earlier gives actual failure of \(\HH\) for certain such envelopes.

\logsub{A weaker lower bound on the real part}
The same calculation permits a subpower loss in the lower real exponent. Suppose \(F,G\ge1\) are nondecreasing subpower functions and that
\[
        N(r)\le C r^{-\alpha}F(1/r),\qquad
        1+\re\psi(\xi)\ge c z^\alpha/G(2z),\quad z=|\xi|,
\]
near zero and infinity, respectively. For a driftless subordinator these hypotheses imply \(\HH\) if \(\int^\infty dt/[t(F(t)G(t))^{1/(2-\alpha)}]=\infty\). Indeed \(M_1(r)\le\int_0^r N(y)dy\), so the preceding small-jump estimate holds with \(E=F(z^4)\) and \(r=z^{-1}[E G(2z)]^{-1/(2-\alpha)}\). The sine split gives \(|\im\psi|/(1+\re\psi)\lesssim [E G(2z)]^{1/(2-\alpha)}\). For large \(z\), \(G(2z)\le G(z^4)\), and \(1+\re\psi\gtrsim z^{\alpha/2}\) supplies both the majorant argument and smooth positive-time densities. The power substitution again applies. Thus a logarithmic loss \(Q\) in a density lower bound \(c x^{-1-\alpha}/(\log(e/x))^Q\) and loss \(P\) in the upper bound suffice for \(\HH\) when \(P,Q\ge0\) and \(P+Q\le2-\alpha\). Integration over \([1/(2z),1/z]\) gives the required lower real exponent. This last statement asserts sufficiency only.

\logsub{Moving both logarithmic bounds}\label{sub:logshift}
The conclusions depend only on the difference between the logarithmic exponents. For \(l\in\mathbb R\) and \(L(z)=\log(e+z)\), replace \eqref{lo:cap} by
\begin{equation}\label{lo:tilt}
       c x^{-1-\alpha}L(1/x)^l
       \le j(x)\le C x^{-1-\alpha}L(1/x)^{l+P}.
\end{equation}
Every such subordinator satisfies \(\HH\) when \(0\le P\le2-\alpha\). For every \(P>2-\alpha\), the class contains a subordinator that satisfies \(\HH\) and fails Rao's test. For every \(P>P_0(\alpha)\) an example in the class fails \(\HH\) and has the density and energy properties proved above. In particular the upper bound may be the pure power \(C x^{-1-\alpha}\), with all of the logarithmic loss placed in the lower bound by taking \(l=-P\).

The jump index is \(\alpha\) since the small-jump \(p\)-moment diverges for \(p<\alpha\) and is finite for \(p>\alpha\). In this formulation the endpoint moment at \(p=\alpha\) can be finite, for example if \(l+P<-1\).

Write \(h(z)=z^\alpha L(z)^l\). The background density \(e^{-x}x^{-1-\alpha}L(1/x)^l\) gives \(\re\psi_B(z)\asymp |\psi_B(z)|\asymp h(z)\) at infinity. The lower bound follows on \([1/(2z),1/z]\). For the upper bound, splitting at \(1/z\) and summing dyadic intervals gives geometric series times fixed powers of their indices. In the positive interpolation proof replace the lower power by \(h(z)\) and the upper multiplier by \(L(z)^{l+P}\). The balancing radius is between constant multiples of \(z^{-1}L(z)^{-P/(2-\alpha)}\) and \(z^{-1}\). For this radius \(r\), \(\log(e/r)\asymp L(z)\) even when \(l<0\), and the resulting bound is \(|\im\psi|/(1+\re\psi)\lesssim L(z)^{P/(2-\alpha)}\).

In the example violating Rao's test replace the mass by \(A_n=h(z_n)F_n^2\), where \(F_n=(\log z_n)^{P/(2-\alpha)}\). At \(z_n\) the real part of the exponent is of order \(h(z_n)\), and the modulus of the imaginary part is of order \(h(z_n)F_n\). The integral bound for any majorant still has the summable terms \(C2^n/F_n\). For energy decay take \(R_n=z_n^{3/2}\). Then \(D(R_n)\lesssim h(R_n)\), and \((z/R_n)^2 h(R_n)\lesssim 1+h(z)\) for \(z\le R_n\). Indeed \(z^2/h(z)\) is eventually increasing since \(2-\alpha>0\). Also \(h\) is eventually increasing, which supplies the uniform lower bound above \(R_n\). The same estimates give \(\HH\).

For the negative construction keep the optimized parameters \(D,K,a,s\) and round up to a power of two the positive frequency
\[
 b_n^{1/\alpha}(t_n/t_1)^{-D/\alpha}
       \bigl[L(b_n)/L(1)\bigr]^{-l/\alpha}.
\]
Thus \(q_1=1\), \(h(q_n)\asymp b_n t_n^{-D}\), and \(\log q_n\asymp n\log n\). For large \(n\), \(L(b_{n+1})/L(b_n)\to1\), so \(q_{n+1}/q_n\asymp m_n^{1/\alpha}\). For initialization this logarithm ratio is at most \(C_K\log(e+t_n)\) at every \(n\). The lower bound \(c m_n^{1/\alpha}[\log(e+t_n)]^{-|l|/\alpha}\) for the frequency ratio exceeds \(4L_n\) throughout if \(n_0\) is large, since \(K(1/\alpha-1)>a\).

Take the width to be the minimum of \(x_n/4\) and \(A_nx_n^{1+\alpha}L(1/x_n)^{-l-P}\). Since \(A_n x_n^\alpha\asymp t_n^{D+G_0}L(q_{n+1})^l\), the second width is eventually the smaller one. Its ratio to \(x_n\) is a power of \(t_n\) times a power of \(\log t_n\) up to constants. Hence \(L(1/\epsilon_n)\asymp L(q_{n+1})\). For \(z\ge1\) and \(0<\epsilon\le1\), putting \(u=z\epsilon\) gives
\[
   \min(1,z\epsilon)\le C_{\alpha,l}\,
           h(z)\epsilon^\alpha L(1/\epsilon)^{-l}.
\]
Indeed either ratio of \(L(z)\) and \(L(1/\epsilon)\) is at most \(1+|\log u|\), and \(\min(u^{1-\alpha},u^{-\alpha})(1+|\log u|)^{|l|}\) is bounded. The weighted smoothing series is bounded by a constant times
\[
     \sum_n t_n^{(1+\alpha)(D+G_0)} L(q_{n+1})^{-\alpha P},
\]
which is finite by the final optimized inequality. Throughout a last-\(n\) window, \(c q_n\le|\xi|\le C q_n L_n\), and \(L_n\) grows only polynomially in \(n\). Thus \(L(|\xi|)\asymp L(q_n)\). The exponent bounds use \(h(q_n)\asymp b_n t_n^{-D}\) for the real lower bound and \(O(b_n t_n^{-D}U^\alpha)\) for the smooth error. The three energy sums, the restricted-window lower bound and the proper-group comparisons have exactly the powers verified above. The new density attains both endpoints in \eqref{lo:tilt} on sequences decreasing to zero.

\halfintro
\noindent\textit{Proof of Theorem~\ref{th:logs} at order one half.}
At \(\alpha=1/2\) we improve the bound \(P>23\) in \eqref{lo:optimized} to \(P>8\). Symmetric smoothing reduces the error in the imaginary part. We keep the last Fourier digit to estimate the weight of windows where this part may be small. Write \(l_0\) for the common logarithmic exponent. We first take \(l_0=0\), as in \eqref{lo:cap}.

\halfsub{Sequences and conditional Fourier weights}
Set \(\delta=\min\{(P-8)/20,1/20\}\), \(a=1+\delta\), \(K=2+3\delta\), \(C=1+\delta\), and \(s=4/5\). Then \(D=P-3K-C>1\) and
\begin{equation}\label{hf:choice}
  K>2a,\qquad C>a/2,\qquad
    (C+1)/3<s<\min\{C,K-a,2K-3a\}.
\end{equation}
Use the optimized sequences with \(q_n^{1/2}\asymp b_nt_n^{-C}\), \(L_n=m_n\lceil t_n^a\rceil\) and \(q_{n+1}/q_n\asymp m_n^2\). For fixed \(P\) the estimates hold at all sufficiently large levels, uniformly over their digits and window points. Let \(\varphi\) be an even smooth probability density compactly supported in \((-1,1)\). Use it to smooth the atom of mass \(A_n\) about \(x_n\) at width \(\epsilon_n=\min(x_n/4,A_nx_n^{3/2}L(1/x_n)^{-P})\), where \(L(z)=\log(e+z)\). Each bump is supported in \((3x_n/4,5x_n/4)\) and has first moment exactly \(A_nx_n\). The height fits the cap since \(A_nx_n^{1/2}\asymp t_n^{K+C}\), and
\begin{equation}\label{hf:width}
             \epsilon_n/x_n\lesssim t_n^{K+C-P}=t_n^{-2K-D}.
\end{equation}
Add a smooth positive background density equal to \(x^{-3/2}\) for \(x\le1\) with finite first moment at infinity. The gaps give the lower density order. By \eqref{hf:width}, eventually \(\epsilon_n<x_n/4\), so the upper order is attained at \(x_n+u\epsilon_n\) for fixed \(u\) with \(\varphi(u)>0\). As before the real part of the background exponent grows at least as \(c|\xi|^{1/2}\). The full law has finite first moment, smooth bounded positive-time densities with bounded derivatives, and Lebesgue resolvent densities.

Use the same Riesz probability, separated windows and coefficients as in \eqref{ty:weights}. For \(M_i=L_i/m_i=\lceil t_i^a\rceil\), the deficits \(1-S_i/m_i=O((1+\log M_i)/M_i)\) are summable. Hence \(\prod_i(S_i/m_i)>0\). On a last-\(n\) window write
\[
  B=b_n,\quad t=t_n,\quad l=\ell_n\ne0,\quad y=k/B,\quad
  h_0=\sum_{i\le n-2}b_i\ell_i,\quad v=\ell_{n-1}/m_{n-1}=y-h_0/B-l .
\]
Then \(|h_0|/B\le\eta=T_{n-2}/B=O(t^{a-K})\), \(|v|\lesssim t^a\), \(|l-y|\lesssim t^a\), and \(|y|\lesssim m_nt^a\). Also \(|Q|\asymp q_n|l|\) since \(P_{n-1}<q_n/2\). Define \(w_l(k)\) to be the total squared coefficient weight for this fixed \(k,l\) at level \(n\). Every compatible prefix has \(h_0\equiv k\pmod {b_{n-1}}\), and these prefixes have total weight at most one. The penultimate digit is determined by the prefix, \(k\) and \(l\). Applying the sinc bound to \(v\) gives
\begin{align}
 w_l(k)&\lesssim |c_n(l)|^2(1+|l-y|)^{-2}\,
                      \mathbf 1_{\{|l-y|\le C_1t^a\}},\notag\\
 w_l(k)&\lesssim (|y|+\eta)^2(1+|l|)^{-2}\,
                      \mathbf 1_{\{|l|\le C_2t^a\}},\qquad |y|\le1/2 .\label{hf:weight}
\end{align}
Indeed in the second range \(|\sin(\pi v)|\le\pi(|y|+\eta)\) and \(|v|\gtrsim|l|\) for all sufficiently large \(n\).

\halfsub{The real and imaginary errors}
Work first at the window center \(z=2\pi Q\). The finite first moment bounds the change in the exponent across each window by a constant. For \(j<n\) put \(\theta_j=2\pi Q_{\le j}/q_{j+1}\). The linear terms still sum to \(-2\pi ik\). For \(j\le n-2\), the atomic quadratic errors sum to \(O(Bt^{-2K+2a})\), by bounding the last of the eventually geometrically increasing bounds \(b_jt_j^{2a}\). At \(j=n-1\), \(|\theta_{n-1}|\lesssim t^{-K}(1+|v|)\) and \(A_{n-1}\asymp Bt^K\). Thus the real and imaginary remainders are bounded by
\[
       C_3Bt^{-K}(1+|l-y|)^2,\qquad C_3Bt^{-2K}(1+|l-y|)^3 ,
\]
respectively, using the quadratic cosine and cubic sine estimates. For the smoothed jumps with \(j\ge n\), use the exact first moment, \(|x|\le5x_j/4\) and the total first moment \(d_n\). The two remainders are at most \(C_3 |Q|^2x_nd_n\) and \(C_3|Q|^3x_n^2 d_n\), of orders \(Bt^{-2K}(1+|l|)^2\) and \(Bt^{-4K}(1+|l|)^3\).

Smoothing the atoms with \(j\le n-3\) changes the exponent by \(O(A_{n-3})=O(Bt^{-K})\). For \(j=n-2,n-1\) the change equals \(A_j e^{i\theta_j}[1-\widehat\varphi(z\epsilon_j)]\) term by term. The bracket is real and bounded in modulus by \(C_4\min(1,|z|^2\epsilon_j^2)\), by evenness. With \(e_n=t^{-D}\), the phase-width products are at most constant multiples of \(e_n(1+|l|)\) and \(e_n t^{-2K}(1+|l|)\), respectively. At level \(n-2\) we have \(A_{n-2}\asymp B\). At level \(n-1\), \(A_{n-1}/B\asymp t^K\), so the smoothing error divided by \(B\) is \(O(t^{-3K}e_n^2(1+|l|)^2)\). This is \(O(1)\) even when \(e_n(1+|l|)>1\), since \(|l|\le L_n=O(t^{K+a})\) and \(K>2a\). Thus the sum of the two smoothing errors has modulus at most
\[
       C_5 B\min\{1,e_n^2(1+|l|)^2\}.
\]
The sum of their imaginary parts has modulus \(O(Bt^{a-K})\), since \(|\sin\theta_j|\lesssim t^{a-K}\) on these two earlier levels. The exponent of the background has modulus \(O(Bt^{-C}(1+|l|)^{1/2})\). Everywhere on the windows \(1+\re\psi\gtrsim Bt^{-C}\). In particular \(1+\re\psi\) is bounded by a constant times one plus \(B\) times the sum of
\begin{equation}\label{hf:real}
 \begin{gathered}
 t^{-K}+t^{-2K+2a},\quad t^{-K}(1+|l-y|)^2,\quad t^{-2K}(1+|l|)^2,\\
 \min\{1,e_n^2(1+|l|)^2\},\qquad t^{-C}(1+|l|)^{1/2}.
 \end{gathered}
\end{equation}

\halfsub{Three energy ranges}
Let \(J\) be the largest integer at most \(Bt^{-s}\). For \(|k|\le J\), \eqref{hf:weight} gives \(\sum_l w_l(k)\lesssim t^{-2s}\) since \(\eta=o(t^{-s})\). Using \(K_1\lesssim t^C/B\) gives a summable level cost \(O(t^{C-3s})\).

In the middle range \(J<|k|\le B/2\), we use the Fourier weights where the imaginary part may be small. Apart from the background term, the errors in the imaginary part are uniformly \(o(Bt^{-s})\). After division by \(B\) their bounds have orders \(t^{-K},t^{-2K+2a},t^{-2K+3a},t^{-4K+3a},t^{a-K}\), all \(o(t^{-s})\) by \eqref{hf:choice}. Therefore \(|\im\psi|\gtrsim |k|\) if \(1+|l|\le c_0 t^{2C}y^2\) for a sufficiently small fixed \(c_0>0\). We call the remaining digits exceptional and use \(K_1\lesssim t^C/B\) on their windows. The threshold \(t^{2C}y^2\gtrsim t^{2(C-s)}\) tends to infinity, while \(\eta\lesssim|y|\). The second inequality of \eqref{hf:weight} gives exceptional weight per \(k\) at most \(C_6 y^2/(t^{2C}y^2)=C_6 t^{-2C}\). There are \(O(B)\) such integers. Their total exceptional energy is \(O(t^{-C})\).

For all other middle digits, apply \eqref{hf:real} with weight \(O(y^2/(1+|l|)^2)\) and denominator \(\gtrsim k^2\). Since \(By^2/k^2=1/B\), summing \(O(B)\) integers gives a total bound at that level of
\[
 O(B^{-1}+t^{-K}+t^{-2K+2a}+t^{-K+a}+t^{-2K+a}+e_n+t^{-C}).
\]
Here \(|l|\lesssim t^a\) bounds the two quadratic sums. For the smoothings, split at \(1+|l|=1/e_n\) to obtain \(\sum_l\min\{1,e_n^2(1+|l|)^2\}/(1+|l|)^2=O(e_n)\). For the background term the sum of \((1+|l|)^{-3/2}\) is finite.

For \(B/2<|k|\le T_n\), the imaginary bound \(|\im\psi|\gtrsim |k|\) is uniform. Indeed \(|l|\lesssim t^a+|y|\), \(1/2<|y|\lesssim t^{K+a}\). After division by \(|k|\), the background term and the cubic error at level \(n-1\) are \(O(t^{-C+a/2})\) and \(O(t^{-2K+3a})\). The current and future cubic contribution after division is at most \(C_7(t^{-4K+3a}+t^{-2K+2a})\). All tend to zero, as do the other listed errors. We use the following uniform sum over the mesh \(B^{-1}\mathbb Z\).

\begin{lemma}[Weighted mesh estimate]\label{l:mesh}
Let \(B\ge1\) be an integer, \(l\in\mathbb Z\), and let \(S\) be any finite set of integers with \(|k|/B>1/2\) for \(k\in S\). Then
\[
   \frac1B\sum_{k\in S}
       \frac{1}{(k/B)^2(1+|l-k/B|)^2}
       \le \frac{180}{(1+|l|)^2}.
\]
\end{lemma}
\begin{proof}
Write \(H_0(y)=(1+|y|)^{-2}\). The terms with \(|k|\le B\) contribute at most \(2B+1\) to \(\sum_k H_0(k/B)\). The others contribute at most \(2B^2\sum_{k>B}k^{-2}\le2B\), so the total is at most \(5B\). Translation by the integer \(Bl\) gives the same bound for \(\sum_k H_0(l-k/B)\).

By the triangle inequality and \((u+v)^2\le2(u^2+v^2)\),
\[
 H_0(y)H_0(l-y)\le 2H_0(l)\{H_0(y)+H_0(l-y)\}.
\]
Also \(y^{-2}\le9H_0(y)\) for \(|y|>1/2\). Summing the two envelopes gives the stated bound.
\end{proof}
Apply Lemma~\ref{l:mesh} with the first inequality of \eqref{hf:weight} to every term in \eqref{hf:real} independent of \(y\). The current quadratic term costs \(O(t^{-2K}\sum_l|c_n(l)|^2)=O(t^{-K})\). The earlier errors, the smoothing and background terms, and the constant contribute \(O(t^{-K}+t^{-2K+2a}+e_n+t^{-C}+B^{-1})\). For the penultimate quadratic term, cancel \((1+|l-y|)^2\) against the weight. Only \(O(t^a)\) values of \(l\) remain for each \(k\), giving \(O(t^{-K+a})\).

For fixed \(P>8\), the three ranges together contribute \(O(t^{-1-\delta})\) at level \(n\). Indeed \(C=1+\delta\), \(D\ge1+10\delta\), \(K-a=1+2\delta\) and \(C-3s=-7/5+\delta\le-1-\delta\), while \(B=b_n\) grows faster than every power of \(t=t_n\). Summing over \(n\) and adding the initial levels and the central window gives \(E_1(\nu)<\infty\).

\halfsub{Positive limiting energy and splitting}
On each last-\(n\) window \(|\psi|\lesssim B+|k|\). All errors are \(O(B)\) for \(|y|\le1\). For \(|y|\ge1\) the penultimate quadratic term is \(O(Bt^{-K+2a})\), and the current and future quadratic terms divided by \(|k|\) are \(O(t^{-2K+2a}+t^{-K+a})\). As in Section~\ref{sec:newtype}, restricting the last allowed digit to \(|\ell_{n-1}|\le m_{n-1}/4\) gives \(K_{b_n}\gtrsim b_n^{-1}\) on windows of total squared Fourier mass \(\gtrsim b_n\). Rao's limit theorem for positive measures gives \(\lim_{\lambda\to\infty}E_\lambda(\nu)>0\), so \(\HH\) fails. As before, \(c_n(1)\to1\) and \(b_{n+1}/q_{n+1}\to0\) give singular continuity.

To quantify the lower bound, put \(p_*=\prod_{i\ge1}S_i/m_i>0\). For fixed \(A_0>0\), allow all digits through \(n-2\), restrict \(|\ell_{n-1}|\le A_0m_{n-1}\), and set later digits to zero. At last index \(n-1\) the jump errors are \(O_{A_0}(b_{n-1})\), and the background contributes \(O_{A_0}(b_{n-1}t_{n-1}^{-C}m_{n-1}^{1/2})\). Both are \(o(b_n)\). The earlier digits contribute at most \(T_{n-2}=o(b_n)\) to \(k\). When \(\ell_{n-1}=0\) we have \(|\psi|=O(b_{n-2}+T_{n-2})=o(b_n)\). Thus uniformly on these windows
\[
 b_n K_{b_n}(\xi)
  =\{1+4\pi^2(\ell_{n-1}/m_{n-1})^2\}^{-1}+o(1).
\]
The squared weights sum to at most \(b_n\), so the integrated error is \(o(1)\). The earlier digits give \(\prod_{i\le n-2}S_i/m_i\to p_*\). On \(|\ell_{n-1}|\le A_0m_{n-1}\) the Fej\'er multiplier tends uniformly to one, so the normalized sum over the last digit is a Riemann sum. Sending first \(n\) and then \(A_0\) to infinity yields
\begin{equation}\label{hf:constant}
 \lim_{\lambda\to\infty} E_\lambda(\nu)\ \ge  \frac{2p_*}{3}\int_{\mathbb R}
    \frac{\operatorname{sinc}^2(u)}{1+4\pi^2u^2}\,du
  =\frac{2p_*}{3e}.
\end{equation}
The integral is \(\int_0^1(1-v)e^{-v}dv=1/e\) by the Fourier transforms of the triangular and exponential functions. Increasing \(n_0\) gives \(p_*>1/2\), because \(\sum_{i\ge1}(1+\log M_i)/M_i\to0\) as \(n_0\to\infty\). Thus the limit can be guaranteed to exceed \(1/(3e)\) for the specified normalization.

Choose the cutoffs in the gaps \((5x_{j+1}/4,3x_j/4)\) between the centered bumps. For each nonempty proper subsum, \(\nu\) has infinite energy at every fixed order since \(b_{n+1}/(q_nL_n)^{1/2}\asymp t_n^{K/2+C-a/2}\to\infty\). At the single digit \(l=y=1\) all real and imaginary errors are \(o(B)\), giving both ordered failures of the imaginary-part condition.

For general \(l_0\), take \(h(z)=z^{1/2}L(z)^{l_0}\) and the mesh of Section~\ref{sub:logshift} with \(h(q_n)\asymp b_nt_n^{-C}\). Multiply the background density by \(L(1/x)^{l_0}\) and set \(\epsilon_n/x_n=\min\{1/4,A_nx_n^{1/2}L(q_{n+1})^{-l_0-P}\}\). Since \(A_nx_n^{1/2}\asymp t_n^{K+C}L(q_{n+1})^{l_0}\), the common factor cancels and \eqref{hf:width} follows. On last-\(n\) windows \(L(|\xi|)\asymp L(q_n)\) uniformly because \(L_n\) grows polynomially in \(t_n\). The background exponent thus has real part \(\gtrsim Bt^{-C}\) and modulus \(O(Bt^{-C}(1+|l|)^{1/2})\), giving the same three energy estimates. For a proper group, \(h(q_nL_n)\asymp b_nt_n^{-C}L_n^{1/2}\) gives the exponent \(K/2+C-a/2\) above. This proves Theorem~\ref{th:logs}. At order one half, the estimates in this paper leave open whether a subordinator in this class can fail \(\HH\) when \(3/2<P\le8\).

\section{Energy for proper subsums}\label{sec:energy}
Write \(a_Y=\re\psi_Y\) and \(b_Y=\im\psi_Y\) for a L\'evy process \(Y\). The multiplier in the definition of \(E_q^Y\) in Section~1 is
\[
 K_q^Y(\xi)=\frac{q+a_Y(\xi)}{(q+a_Y(\xi))^2+b_Y(\xi)^2}.
\]
For a sum \(S=X+Y\) of independent processes, Hu and Sun \cite[Theorem 4.1]{HS18} assume that \(S\) and \(X\) have resolvent densities and that \(X\) satisfies \(\HH\). Two further conditions imply \(\HH\) for \(S\). Every finite positive measure of finite \(1\)-energy for \(S\) must have finite \(1\)-energy for \(X\), and \(|b_Y|\) must be bounded by a constant times \(1+a_S\).

\begin{proposition}\label{p:witness}
For either family in Theorem~\ref{th:opening}, and for its countable version, there is one singular continuous probability \(\nu\) such that, for every \(q>0\) and every nonempty proper \(I\),
\[
             E_q^S(\nu)<\infty,\qquad E_q^{X_I}(\nu)=\infty,
             \qquad X_I=\sum_{i\in I}X_i.
\]
For every nontrivial bipartition \(I,I^c\),
\(\sup_\xi |b_{X_{I^c}}(\xi)|/(1+a_S(\xi))=\infty\). In particular both analytic hypotheses above fail in each ordering. Each nonempty proper scalar subsum also fails the constant sector bound, since \(a_{X_I}\le a_S\).
\end{proposition}
\begin{proof}
Section~\ref{sec:newtype} proves the two-power case. For the index-zero family take \(\nu\) from \cite[(4.4) and Proposition 6.1]{First}. Then \(E_1^S(\nu)<\infty\) by \cite[Proposition 5.2]{First}. For \(q>0\), \(K_q/K_1\) lies between \(t\) and \(1/t\), in either order, where \(t=(q+a)/(1+a)\). It follows that \(K_q\le\max(q,q^{-1})K_1\). Fix \(I\) and an omitted label. At its recurring radii, \eqref{e:protected} and the bound on the background give, for \(|\xi|\le R_n\),
\begin{equation}\label{e:cap}
        |\psi_I(\xi)|\le w_I|\psi_B(\xi)|+2D_{\eta_I}(R_n)
                              \le C[1+\log^2(e+R_n)] .
\end{equation}

To bound the Fourier mass from below, we sum over the complete windows of \cite[(4.3)--(4.5)]{First}. These disjoint windows have radius one and centers \(2\pi\sum_{j\le k}q_j\ell_j\), with \(|\ell_j|<L_j\). On each, the squared modulus of the transform is \((1-|u|)^2\prod_{j\le k}|c_j(\ell_j)|^2\), where \(u\in[-1,1]\) is displacement from the center. The coefficients of \cite[(4.1)]{First} satisfy \(\prod_{j\le k}\sum_s|c_j(s)|^2\ge P_* b_{k+1}\) for a fixed \(P_*>0\). With \(H_k=1+2\pi\sum_{j\le k}L_jq_j\) this yields
\begin{equation}\label{e:fourier}
             \int_{-R}^{R}|\widehat\nu|^2\,d\xi\ge (2P_*/3)b_{k+1}
                         \quad (H_k\le R<H_{k+1}).
\end{equation}
The upper endpoint gives \(\log(e+R)\le C(k+1)^3\) by \eqref{e:rates}. Using \(K_q^{X_I}\ge q/(q+|\psi_I|)^2\), \eqref{e:cap} and \eqref{e:fourier} imply
\[
 E_q^{X_I}(\nu)\ge c_q\,2^{8k(k+1)}/(k+1)^{12}\longrightarrow\infty
\]
as \(R=R_n\to\infty\) on the indicated subsequence.

For the imaginary-part estimate take \(j\) with \(2\pi q_j\le R_n<2\pi q_{j+1}\). At \(\xi_j=2\pi q_j\), \cite[Proposition 3.2]{First} applied to the single digit \(\ell_j=1\) gives \(|\psi_S(\xi_j)+2\pi i b_j|\le C(1+j)^6\), while \eqref{e:cap} gives \(|\psi_I(\xi_j)|\le C'(1+j)^6\). Since \(\psi_{I^c}=\psi_S-\psi_I\), the quotient in the proposition is at least
\((2\pi b_j-C''(1+j)^6)/(1+C(1+j)^6)\). This tends to infinity. Interchange \(I\) and \(I^c\) to obtain the other ordering.
\end{proof}

The choice of radii in \eqref{e:protected} must depend on the group. For \(q_j\le R<q_{j+1}\) the whole \((j-1)\)-st bump, \(j\ge2\), has \(Rx\ge1\). Thus \(D_\eta(R)\ge A_{j-1}=b_{j-1}(q_j/q_{j-1}-m_{j-1})\), whereas \(\log\log R\le O(1)+3\log(j+1)\). It follows that \(D_\eta(R)/\log\log R\to\infty\). Along the subsequence chosen for \(I\), additivity of \(D\) forces \(D_{\eta_{I^c}}(R_n)/\log\log R_n\to\infty\).

\section{Two-sided processes with prescribed asymmetry}\label{sec:reflect}
In \cite[Corollary~1.2]{First}, an independent reflected copy run at a different speed gave two-sided scalar counterexamples. The following comparison applies the same construction to the proper subsums and joint processes of Theorem~\ref{th:opening}.

\begin{lemma}\label{l:theta}
Let \(Y\) be a conservative L\'evy process on \(\R^d\) with Lebesgue transition densities at all positive times. Take an independent copy \(\widetilde Y\), start both at zero, and put \(Y^\theta_t=Y_{(1+\theta)t/2}-\widetilde Y_{(1-\theta)t/2}\), \(0\le\theta\le1\). For every \(\theta>0\), \(Y^\theta\) satisfies \(\HH\) if and only if \(Y\) does. At \(\theta=0\) it satisfies \(\HH\).
\end{lemma}
\begin{proof}
If \(\psi_Y=a+ib\), then \(\psi_{Y^\theta}=a+i\theta b\). Convolution preserves the positive-time densities, giving lower semicontinuity of \(1\)-excessive functions as before. For \(\theta>0\) and every \(q>0\),
\[
 K_q^Y\le K_q^{Y^\theta}\le\theta^{-2}K_q^Y.
\]
The positive finite \(1\)-energy classes agree and decay of \(E_q\) as \(q\to\infty\) is equivalent for the two laws. Apply the necessary and sufficient positive-measure criterion \cite[Theorem 5.1]{HSZ}. At \(\theta=0\) the exponent is real, and Rao's criterion holds with \(f=1\).
\end{proof}
\begin{corollary}\label{c:ratio}
For every finite \(m\ge2\) and \(r>1\), the positive and negative \(\HH\) conclusions of Theorem~\ref{th:opening} hold for independent two-sided finite-variation pure-jump L\'evy processes. The L\'evy density \(j\) of each component and of every nonempty scalar subsum is smooth and strictly positive on the two open half-lines and obeys \(j(x)=rj(-x)\) for every \(x>0\). The processes have zero uncompensated drift and finite first moments. For the symmetric choice \(r=1\), every scalar subsum and every coordinate vector, including the full family, satisfies \(\HH\).
\end{corollary}
\begin{proof}
Use independent copies for all coordinates in Lemma~\ref{l:theta}, with \(\theta=(r-1)/(r+1)\). The transformation commutes in law with independent sums and coordinate grouping, so the lemma applies on the line and in each finite product. For an original density \(j_0\) on \((0,\infty)\), the two new densities at \(x,-x\) for \(x>0\) are \((1+\theta)j_0(x)/2\) and \((1-\theta)j_0(x)/2\). This also proves the ratio for the sums. The real part of each exponent stays the same, so its transition densities retain their smoothness. The comparisons in Proposition~\ref{p:witness} persist for \(r>1\) by the energy bounds and \(b\mapsto\theta b\).
\end{proof}

\clearpage
\section*{Lean verification}
The two external potential-theory inputs to the Lean proofs are Blumenthal and Getoor's regularity theorem \cite[Chapter~VI, Theorem~(4.9), p.~288]{BG} and Rao's sufficient condition for \(\HH\) \cite[Theorem~2]{Rao}. We take both as published theorems.

For the atomic example in Section~\ref{sec:atomic}, Lean constructs the independent Poisson processes, identifies the L\'evy measure and proves that \(D\) is thin from every starting point and that its first hitting time from zero is one almost surely. For Theorem~\ref{th:pair}, Lean verifies infinite activity, both attained orders, the transition and resolvent densities, and the singular continuous witness with finite initial energy and positive finite limiting energy. The deduction that \(\HH\) fails uses the regularity theorem for bounded, Lebesgue-integrable excessive functions of the process killed at rate one. See also \cite[p.~3250]{BDK}.

For Theorem~\ref{th:logs}, Lean verifies Rao's hypotheses for every common logarithmic exponent \(l\) when \(P\le2-\alpha\). It checks the parameter choices for \(P>P_0(\alpha)\) and for \(P>8\) at order one half. For the examples violating Rao's test, it derives convergence of the majorant integral and decay of the energy from the estimates in Section~\ref{sec:log}. The estimates for the specific logarithmic jump measures, including the uniform frequency bounds and the sums over levels in Section~\ref{sec:half}, use the written proofs.

For Theorem~\ref{th:opening} and its countable extension, Lean proves independence, the assertions about \(\HH\), and equality in law of the full sum with the original counterexample. It checks the densities and proves index zero in one construction and attainment of both powers in the other. In the countable case all subseries converge uniformly on compact time intervals on a single event of probability one. Lean also verifies Lemmas~\ref{l:cancel} and~\ref{l:mesh} and the energy comparison in Lemma~\ref{l:theta}. The energy and sector comparisons for proper subsums in Proposition~\ref{p:witness} and the application to reflected processes in Corollary~\ref{c:ratio} use the written arguments.

\section*{Contributions and use of generative AI}
Wei Sun and Alex (OpenAI) developed the mathematical arguments and the manuscript jointly. Independent internal AI reviews examined the perturbation and splitting arguments, the two-power and logarithmic constructions, and the Fourier energy estimates. Alex prepared the Lean companion. Wei Sun takes authorial responsibility for the mathematics and the text.

\end{document}